%% file: characterizations.tex
\documentclass{article}

\input{config/preamble}

\input{config/notation}

\input{config/metadata}

\begin{document}

\maketitle

\input{sections/abstract}

\input{sections/introduction}

\input{sections/related}

\input{sections/infomorphisms-between-contexts}

\input{sections/category-of-infomorphisms}

\input{sections/closure-system-examples}

\input{sections/finite-completion}

\input{sections/conclusion}

\input{sections/ai-assistance}

\printbibliography

\end{document}

%% file: config/preamble.tex
\usepackage[T1]{fontenc}
\usepackage{lmodern,authblk}
\usepackage{mathtools,amssymb,amsthm}
\usepackage{array,enumitem,needspace,microtype}
\usepackage[backend=biber,style=numeric,sorting=none,maxbibnames=999]{biblatex}
\usepackage{xurl}
\usepackage[hidelinks]{hyperref}
\DeclareFieldFormat{doi}{\url{https://doi.org/#1}}
\usepackage[nameinlink,noabbrev]{cleveref}
\newtheorem{theorem}{Theorem}[section]
\newtheorem{lemma}[theorem]{Lemma}
\newtheorem{proposition}[theorem]{Proposition}
\newtheorem{corollary}[theorem]{Corollary}
\theoremstyle{definition}
\newtheorem{definition}[theorem]{Definition}
\newtheorem{example}[theorem]{Example}
\theoremstyle{remark}

\AddToHook{env/theorem/begin}{\crefalias{section}{theorem}}
\AddToHook{env/lemma/begin}{\crefalias{section}{lemma}}
\AddToHook{env/proposition/begin}{\crefalias{section}{proposition}}
\AddToHook{env/corollary/begin}{\crefalias{section}{corollary}}
\AddToHook{env/definition/begin}{\crefalias{section}{definition}}
\AddToHook{env/example/begin}{\crefalias{section}{example}}
\AddToHook{env/remark/begin}{\crefalias{section}{remark}}
\numberwithin{equation}{section}

%% file: config/notation.tex
\newcommand{\X}{\mathcal{X}}
\newcommand{\Y}{\mathcal{Y}}

\newcommand{\U}{\mathcal{U}}
\newcommand{\V}{\mathcal{V}}

\newcommand{\f}{\varphi}
\newcommand{\p}{\psi}

\DeclareMathOperator{\Fix}{Fix}

%% file: config/metadata.tex
\title{Characterizations and Completion of Infomorphisms of Lattice-Theoretic
    Contexts}
\author{Levan Tsinadze}
\affil{Department of Computer Science,\\
    Ivane Javakhishvili Tbilisi State University, Tbilisi, Georgia\\
    \href{mailto:levan.tsinadze@tsu.ge}{%
        \nolinkurl{levan.tsinadze@tsu.ge}}}
\date{}
\hypersetup{pdftitle={Characterizations and Completion of Infomorphisms of
            Lattice-Theoretic Contexts},
    pdfauthor={Levan Tsinadze}}

%% file: sections/abstract.tex
\begin{abstract}
    An arbitrary object map between lattice-theoretic contexts extends
    to an infomorphism exactly when the inverse image of each target
    column is a principal ideal with a closed source generator.
    Closure continuity, a residual inequality on closed target extents,
    and monotonicity after target closure are independent and jointly
    characterize this property.
    Taking the intent of each generator gives the unique normalized
    attribute companion. All companions arise by replacing each value
    independently by a source attribute with the same column.
    We give the dual criterion for a prescribed attribute map. For finite
    contexts, an algorithm constructs the normalized companion or exhibits
    a column that fails the test.
    On a five-element lattice, a nonmonotone map passes the test but
    violates the residual inequality at a nonclosed element. In another
    example the identity on objects has exactly four companions, none of
    which preserves binary joins.
    Each infomorphism induces an adjunction between concept lattices.
    Identifying parallel infomorphisms with the same induced map on closed
    extents gives a quotient category equivalent to the full subcategory
    of concept contexts. In the original category, the inclusion has
    neither adjoint. The subcategory is reflective among contexts with
    distinct columns and coreflective among those with distinct rows.
\end{abstract}



%% file: sections/introduction.tex
\section{Introduction}\label{sec:introduction}

The column $J^{-1}(v)$ of a target attribute $v$ consists of the objects
incident with $v$. To \emph{pull back} this column along an object map
$f\colon\X\to\Y$ is to take its inverse image
\[
    f^{-1}[J^{-1}(v)]=\{A\in\X\mid(f(A),v)\in J\}.
\]
An attribute map $g$ is a \emph{companion} of $f$ if, for every $v$,
this set is the source column of $g(v)$. The pair $(f,g)$ is then an
infomorphism. What does
this column condition require of a map between complete lattices when $f$
can reverse some inequalities?

For source incidence $I$ and target incidence $J$, write $c_{I}$ and
$c_{J}$ for the extent closures and $d_{I}$ and $d_{J}$ for the intent
closures. Write
$\mathord{\downarrow}C=\{B\mid B\le C\}$ for the principal ideal generated
by an element $C$ in its lattice. Each target column is such an ideal with
a closed generator. Three independent conditions characterize completion.
Monotonicity of $c_{J}f$ makes each column's inverse image a lower set. A
residual inequality puts its join back in that set, and $fc_{I}\le c_{J}f$
makes the join closed. This generator determines all possible companions.
Example~\ref{characterizations:ex:distinct-companions} shows how
residuation can fail away from closed targets even for a completable
map and a nonempty defining join. For a familiar operation, consider
addition of two bounded counts. Whether the sum admits a companion
depends on which questions the attributes can ask about it.
Example~\ref{characterizations:ex:addition-two-incidences} computes
the companions for two choices of incidence.
Example~\ref{characterizations:ex:diamond-companions} shows why even
the identity on objects may have no join-preserving companion. Two
different joins in a powerset would have to represent the same element
of the five-element diamond.

A second question is which distinctions between infomorphisms survive
passage to concepts. Closed representatives identify objects with the
same row and attributes with the same column (biextensional collapse).
Before taking the quotient, a two-element total context rules out both
adjoints to the inclusion of concept contexts. After
identifying morphisms with the same closed action, the inclusion followed
by the quotient is a quasi-inverse to the induced concept functor.
For example, exchanging two dense open sets in Cantor space can reverse
an inclusion while inducing the identity on regular open sets
(Example~\ref{characterizations:ex:bitopological-open-closed}).

\subsection{Organization}\label{sub:organisation}

\Cref{sec:related} gives the Chu, scale-measure, and residuation
antecedents. \Cref{characterizations:sect:inf-latt-theor-contxt} proves
the completion criteria and constructs the concept adjunction.
\Cref{characterizations:sec:category-of-infomorphisms} describes its
kernel and the one-sided restrictions admitting adjoints.
\Cref{characterizations:sec:closure-topology} applies the criteria to
Pareto frontiers, topological spaces and biframes.
\Cref{sec:finite-completion} gives the finite test and its cost.
The two completion criteria, the quotient equivalence and the finite
column test have been formalized in Lean~4.

%% file: sections/related.tex
\section{Related work}\label{sec:related}

Yao, Han, and Wang define lattice-theoretic contexts by Galois ideals.
Their Lemma~4.12 and Theorem~4.13 identify their concepts with those of
the ordinary context on the same carrier sets by sending $(A,u)$ to
$(\mathord{\downarrow}A,\mathord{\downarrow}u)$
\cite{characterizations:FCA_Latt_Theor}.
We take the usual function-pair infomorphisms between these ordinary
contexts \cite[Definition~103]{verified:ganter-wille-2024-fca}.

Pratt's column criterion for Chu continuity says that an object function
admits an attribute component precisely when each target column pulls
back to a source column. Distinct source columns give uniqueness
\cite[Section~3, pp.~322--324]{characterizations:pratt-1999-representational}.
Ern\'e \cite[Lemma~3.1]{erne-contexts}
characterizes extent continuity by inverse images of columns and by
an inclusion for the closure of every subset.
In an ordinary context this condition asks only that each inverse image be
an extent. It defines the scale measures of Ganter and Wille
\cite[Definition~104 and Proposition~129]{verified:ganter-wille-2024-fca},
studied further by Hanika and Hirth \cite{hanika-hirth}. In a Galois ideal
every extent of the underlying ordinary context is a single column, so the
two tests agree. Our object-side theorem resolves this common test into
three independent conditions on the original lattice map. Its companion
formula chooses a closed representative even when attributes have identical
columns.

Resende's continuous maps of sup-lattice 2-forms preserve arbitrary joins
in both components \cite[Definition~4.2]{verified:resende}. With incidence
given by the zero value of the form, his Proposition~4.4 gives the residual
identities of Proposition~\ref{characterizations:prop:inverse-fiber-join}
for such maps. His Proposition~4.6 treats completion when both forms are
faithful on the right (their columns are distinct).
Example~\ref{characterizations:ex:diamond-companions} shows how repeated
source columns can obstruct every join-preserving choice of companion.
Resende's Example~4.3 gives the criterion $fc_{I}\le c_{J}f$ for a
join-preserving $f$ and identifies its companion with the right adjoint
restricted to closed elements. Our application to direct images of
point maps uses this specialization.
Corollary~\ref{characterizations:cor:normalized-adjoint-completion}
identifies the adjunction that remains for arbitrary completable maps.
For monotone $f$, the equation $c_{J}fc_{I}=c_{J}f$ also appears as the unary
completeness condition for abstract interpretation
\cite[Definition~3.2(i)]{characterizations:giacobazzi-ranzato-scozzari}.
Completion to an infomorphism additionally requires $c_{J}f$ to preserve
arbitrary joins into the lattice of $c_{J}$-closed extents.

In a frame $L$, write $a^{*}$ for the largest element disjoint from $a$
and put $\beta_{L}(a)=a^{**}$. Banaschewski and Pultr ask when a map
$f\colon L\to M$ induces a frame homomorphism $H$ between the
Booleanizations with $\beta_{M}f=H\beta_{L}$
\cite[Sections~1.1 and~4.2]{banaschewski-pultr-booleanization}.
For frame homomorphisms $f$, their criterion is $f\beta_{L}\le\beta_{M}f$.
In Section~4.2 they also consider arbitrary maps $f$ for which the
induced $H$ is a frame homomorphism.
For the incidence $a\wedge b=0$, Corollary~%
\ref{characterizations:cor:normalized-adjoint-completion} requires only
that the induced $H$ preserve arbitrary joins. For example, on the
powerset of $\{x,y\}$ with $x\ne y$, the map to $\{0<1\}$ testing
nonemptiness preserves all joins. Both Booleanizations are identities,
so $H=f$. The companion sends $0$ to $\varnothing$ and $1$ to $\{x,y\}$.
Both singletons have image $1$, but their intersection has image $0$.
Thus $H$ fails to preserve binary meets.

The induced concept adjunction transports the classical closed direct
image and inverse image under Yao, Han, and Wang's identification
\cite[Theorem~8]{characterizations:krotzsch-hitzler-zhang-2005-morphisms}.
Kr\"otzsch also describes infomorphisms via dual bonds
\cite[Propositions~4.4.3--4.4.4]{krotzsch-thesis}. For classifications
and enriched
concept functors see Kent and Shen--Zhang
\cite{characterizations:kent-2002-dcs,
    characterizations:shen-zhang-2013-concept-functors}.
Mori associates a Chu correspondence to a Chu map and constructs the
Galois functor on correspondences
\cite[Propositions~43 and~53, Theorem~73]
{characterizations:mori-2008-chu-correspondences}. In his Section~4.1
the category used for the equivalence has extensional and intensional
contexts as objects. The all-context formulation for relational
correspondences is given in \cite[Corollary~3.4.5]{shen-tao-zhang}.
Our quotient starts with function pairs on the given carriers. Two such
pairs determine the same arrow precisely when their closed actions agree.
The closed carriers realize Chu biextensional collapse
\cite[Section~2.1.1]{characterizations:hughes-2003-biextensional}.
The one-sided reflection and equality of arrows under collapse have their
Chu antecedents in \cite[Proposition~2.2 and the discussion following it]
{characterizations:abramsky-2009-big-toy-models}.

Other morphism conventions lead to different representation questions.
Ganter treats relational Galois connections originating with Xia
\cite{ganter-relational}. Moshier uses compatible relations as arrows
between polarities \cite[Definition~2.6]{moshier-polarities}.
Goldblatt uses bounded morphisms of polarities with operators
\cite{goldblatt-polarities}. For spaces
equipped with two preorders and their upset topologies, Massas shows
that inverse images under $b$-morphisms commute with regularization and induce
complete lattice homomorphisms on the regular open sets
\cite[Section~2.1, Lemma~2.4]{massas-b-frame-duality}.
Example~\ref{characterizations:ex:bitopological-open-closed}
starts with a function on open sets.
Lattice-valued Chu systems allow graded incidence \cite{denniston-chu}.
Here incidence is binary and the two carriers are themselves lattices.

Pattern structures give a concrete instance
\cite{characterizations:ganter-kuznetsov-2001-pattern-structures}.
For a complete description lattice $D$ and a map $\delta\colon G\to D$,
put $F(A)=\bigwedge_{x\in A}\delta(x)$ for $A\subseteq G$ and $(A,u)\in I$ iff
$u\le F(A)$. A monotone, contractive, idempotent projection $\psi$ gives
a description lattice $E$ of fixed points, where meets are computed by
applying $\psi$ to ambient meets. For the projected descriptions
$\psi\delta$, this gives $F_{\psi}(A)=\psi(F(A))$
\cite[arXiv version, Section~3.2, Theorem~2]
{characterizations:buzmakov-kuznetsov-napoli-2015-projections}.
For $u\in E$, monotonicity and contractivity give
$u\le F(A)$ iff $u\le\psi(F(A))$, since $\psi(u)=u$.
Thus the identity on $\mathcal{P}(G)$ and the inclusion
$E\hookrightarrow D$ form an infomorphism to the projected context.

%% file: sections/infomorphisms-between-contexts.tex
\section{Infomorphisms between contexts}
\label{characterizations:sect:inf-latt-theor-contxt}

We derive the closure inequalities forced by the incidence law and the
residual conditions for completing a prescribed component, then construct
the induced concept-lattice adjunction. The categorical consequences and
examples follow in
\Cref{characterizations:sec:category-of-infomorphisms,%
    characterizations:sec:closure-topology}.

\input{sections/parts/infomorphisms-closure-continuity}

\input{sections/parts/residual-completion-normalization}

\input{sections/parts/concept-lattice-adjunctions}

%% file: sections/parts/infomorphisms-closure-continuity.tex
\subsection{Incidence and closure continuity}
\label{characterizations:sec:infomorphisms-closure-continuity}

In a lattice-theoretic context the object and attribute lattices are complete.
A join-homomorphism preserves arbitrary joins, including the empty join.
We use the dual convention for meet-homomorphisms and read composition
from right to left.
We first recall the order structure behind incidence, following
\cite{characterizations:shmuely-1974-galois-connections,
    characterizations:FCA_Latt_Theor}.
For a relation $I\subseteq\X\times\U$, the sets
\[
    I(A):=\{u\in\U\mid(A,u)\in I\},
    \qquad
    I^{-1}(u):=\{A\in\X\mid(A,u)\in I\},
\]
for $A\in\X$ and $u\in\U$, are called its \emph{incidence fibers}, or
\emph{sections}. They are the row at $A$ and the column at $u$,
respectively.

A \emph{lattice-theoretic context} $(\X,\U,I)$ consists of complete lattices
$\X$ and $\U$ and a \emph{Galois ideal} $I\subseteq\X\times\U$.
Here this means that $I$ is downward closed in the product order and that
each fiber is closed under arbitrary joins, including the empty join.
Explicitly, for every indexed family $(A_{t})_{t\in T}$ in $\X$, every
indexed family $(u_{t})_{t\in T}$ in $\U$, and fixed $A\in\X$, $u\in\U$,
\begin{equation}
    \label{characterizations:eq:galois-ideal-joins}
    \begin{aligned}
        (\bigvee_{t\in T}A_{t},u)\in I
         & \quad
        \Longleftrightarrow\quad (A_{t},u)\in I\text{ for every }t\in T, \\
        (A,\bigvee_{t\in T}u_{t})\in I
         & \quad
        \Longleftrightarrow\quad (A,u_{t})\in I\text{ for every }t\in T.
    \end{aligned}
\end{equation}
In particular, $(\bot_{\X},u)\in I$ and $(A,\bot_{\U})\in I$.
The joins of these fibers define the antitone maps
\begin{equation}
    \label{characterizations:eq:galois-maps}
    F_{I}(A)=\bigvee\{u\in\U\mid(A,u)\in I\},
    \qquad
    G_{I}(u)=\bigvee\{A\in\X\mid(A,u)\in I\}.
\end{equation}
Each incidence fiber is a lower set closed under arbitrary joins, so it is
a principal ideal whose greatest element is its join. Thus $F_{I}(A)$ and
$G_{I}(u)$ are the unique generators of the corresponding principal ideals:
\begin{equation}\label{characterizations:eq:fibers-principal-ideals}
    I(A)=\mathord{\downarrow}F_{I}(A),
    \qquad
    I^{-1}(u)=\mathord{\downarrow}G_{I}(u).
\end{equation}
The Galois maps therefore satisfy
\begin{equation}
    \label{characterizations:eq:incidence-galois-equivalence}
    (A,u)\in I
    \quad\Longleftrightarrow\quad
    u\le F_{I}(A)
    \quad\Longleftrightarrow\quad
    A\le G_{I}(u).
\end{equation}
This equivalence is the defining property of an antitone Galois connection.
It gives $F_{I}G_{I}F_{I}=F_{I}$ and $G_{I}F_{I}G_{I}=G_{I}$.
Write $c_{I}:=G_{I}F_{I}$ and $d_{I}:=F_{I}G_{I}$ for the closure
operators on $\X$ and $\U$, respectively, and likewise for $J$. Each
is monotone, extensive, and idempotent. For instance, $A\le c_{I}(A)$
and $c_{I}(c_{I}(A))=c_{I}(A)$. Write $\Fix(c_{I})$
for the set of closed extents, the fixed points of $c_{I}$.

The generators $F_{I}(A)$ and $G_{I}(u)$ in
\eqref{characterizations:eq:fibers-principal-ideals} are closed.
An element lies below a closed bound exactly when its closure does.
Thus closing either coordinate leaves incidence unchanged:
\begin{equation}
    \label{characterizations:eq:concept-functor-incidence-invariance}
    (A,u)\in I \Leftrightarrow (c_{I}(A),u)\in I
    \Leftrightarrow (A,d_{I}(u))\in I
    \Leftrightarrow (c_{I}(A),d_{I}(u))\in I.
\end{equation}

A \emph{lattice-theoretic formal concept} is a pair $(A,u)$ with
$F_{I}(A)=u$ and $G_{I}(u)=A$.  Its coordinates are called its extent and
intent.  Concepts are ordered by
\begin{equation}
    \label{characterizations:eq:concept-order}
    (A,u)\le(B,w)\quad\Longleftrightarrow\quad A\le B
    \quad\Longleftrightarrow\quad w\le u.
\end{equation}
They form a complete lattice: projection to extents identifies them with
the fixed points of $c_{I}$, whose meets are ambient meets and whose
joins are obtained by closing ambient joins.  This is the closure-system
form of the concept-lattice construction~
\cite{characterizations:FCA_Latt_Theor,
    characterizations:davey-priestley-2002}.

We compare contexts $(\X,\U,I)$ and $(\Y,\V,J)$ by a pair of maps
satisfying the following incidence equivalence.

\begin{definition}[Infomorphism]
    \label{characterizations:def:infomorphism}
    An \emph{infomorphism}
    \begin{equation}
        \label{characterizations:eq:infomorphism-type}
        (f,g) \colon (\X,\U,I) \to (\Y,\V,J)
    \end{equation}
    consists of an object-side map $f \colon \X \to \Y$ and a contravariant
    attribute-side map $g \colon \V \to \U$ satisfying the
    \emph{infomorphism law}
    \begin{equation}
        \label{characterizations:eq:infomorphism-law}
        (A,\,g(v)) \in I \;\iff\; (f(A),\,v) \in J ,
    \end{equation}
    for all $A\in\X$ and $v\in\V$. Thus testing $g(v)$ on $A$ gives the
    same result as testing $v$ on $f(A)$.
\end{definition}

The component maps are arbitrary functions. Transposing a context
exchanges its carriers, with reversed incidence given by
$(u,A)\in I^{\mathsf{T}}$ iff $(A,u)\in I$. Thus transposing both
contexts sends $(f,g)$ to $(g,f)$ in the reverse direction.

For closure operators $c_{I}$ and $c_{J}$, a map
$h\colon\X\to\Y$ is called \emph{closure-continuous} if
\begin{equation}
    \label{characterizations:eq:closure-continuity}
    h(c_{I}(A))\le c_{J}(h(A))
    \qquad(A\in\X).
\end{equation}
This order-theoretic convention is used throughout the paper; it does not
by itself imply that $h$ is monotone.  For powerset lattices and a
direct-image map, it is the usual continuity condition for closure spaces
\cite[Section~1]{characterizations:shen-zhang-2013-concept-functors}.

The incidence law forces both components to be closure-continuous.

\begin{proposition}[Closure continuity of infomorphisms]
    \label{characterizations:prop:infomorphism-continuity}
    For any infomorphism $(f,g)\colon (\X,\U,I) \to (\Y,\V,J)$ and for all
    $A \in \X$ and $v \in \V$,
    \begin{equation}
        \label{characterizations:eq:infomorphism-closure-inequalities}
        f\bigl(c_{I}(A)\bigr) \;\le\; c_{J}\bigl(f(A)\bigr)
        \quad\text{and}\quad
        g\bigl(d_{J}(v)\bigr) \;\le\; d_{I}\bigl(g(v)\bigr).
    \end{equation}
\end{proposition}

\begin{proof}
    Set $v=F_{J}f(A)$. Since $(f(A),v)\in J$, we have $(A,g(v))\in I$.
    Closing $A$ preserves incidence by
    \eqref{characterizations:eq:concept-functor-incidence-invariance}.
    The infomorphism law now gives $(f(c_{I}(A)),v)\in J$, hence
    $f(c_{I}(A))\le G_{J}(v)=c_{J}f(A)$. Applying this
    argument to $(g,f)$ on the transposed contexts gives the second
    inequality.
\end{proof}

Closure continuity is therefore necessary on both sides.  The completion
problem asks which further conditions on one component make it sufficient.

%% file: sections/parts/residual-completion-normalization.tex
\subsection{Residual completion criteria and canonical normalization}
\label{characterizations:sec:residual-characterizations}

The converse direction uses a residual candidate.  For an arbitrary map
$f\colon\X\to\Y$ between complete lattices and $C\in\Y$, put
\begin{equation}
    \label{characterizations:eq:residual-candidate}
    S_{C}=f^{-1}[\mathord{\downarrow}C]=\{A\in\X\mid f(A)\le C\},
    \qquad f^{*}(C)=\bigvee S_{C}.
\end{equation}
For an arbitrary map $f$, this formula need not define a right adjoint to
$f$. The map $f^{*}$ is nevertheless monotone, since $C\le D$ implies
$S_{C}\subseteq S_{D}$, and it always satisfies
\begin{equation}\label{characterizations:eq_inverse_ge}
    A\le f^{*}f(A).
\end{equation}
If $f$ preserves arbitrary joins, then
\begin{equation}
    \label{characterizations:eq:residual-adjunction}
    f(A)\le C\quad\Longleftrightarrow\quad A\le f^{*}(C).
\end{equation}
This is the complete-lattice adjoint criterion: the join defining $f^{*}(C)$
maps below $C$ when $f$ preserves arbitrary joins
\cite{characterizations:ore-1944-galois-connexions,
    characterizations:erne-1993-primer-galois-connections,
    blyth-janowitz,characterizations:davey-priestley-2002}.

Applying the residual-candidate formula to both components of an
infomorphism gives the following identities on values of the Galois maps,
without requiring join preservation.

\begin{proposition}[Residual identities for infomorphisms]
    \label{characterizations:prop:inverse-fiber-join}
    Let $(f,g)\colon(\X,\U,I)\to(\Y,\V,J)$ be an infomorphism.
    Then, for every $A\in\X$ and $v\in\V$,
    \begin{equation}\label{characterizations:eq:inverse-fiber-join-f-g-g-f}
        f^{*}(G_{J}(v))=G_{I}(g(v))
        \quad \text{and} \quad
        g^{*}(F_{I}(A))=F_{J}(f(A)).
    \end{equation}
\end{proposition}
\begin{proof}
    For fixed $v$, the infomorphism law gives
    $f(B)\le G_{J}(v)$ iff $B\le G_{I}(g(v))$. Hence
    $S_{G_{J}(v)}=\mathord{\downarrow}G_{I}(g(v))$.
    Its join in $\X$ is $G_{I}(g(v))$, giving the first identity.
    For fixed $A$, the same law gives $g(w)\le F_{I}(A)$ iff
    $w\le F_{J}(f(A))$. The join of all such $w$ in $\V$ is therefore
    $F_{J}(f(A))$, giving the second identity.
\end{proof}

These identities supply the necessary residual bound in the following
completion criterion.

\begin{theorem}[Object-side completion criterion]
    \label{characterizations:thm:infomorphism-characterization}
    Let $(\X,\U,I)$ and $(\Y,\V,J)$ be lattice-theoretic contexts, and let
    $f\colon \X\to \Y$ be a map between complete lattices.
    There exists a map $g\colon \V\to \U$ such that $(f,g)$ is an infomorphism
    if and only if the following conditions are satisfied:
    \begin{itemize}
        \item $f$ is closure-continuous with respect to the extent-closure
              operators
              $c_{I}$ and $c_{J}$.
        \item For every $v \in \V$,
              $ff^{*}(G_{J}(v)) \le G_{J}(v)$.
        \item For all $A,B\in \X$, if $A\le B$ then
              $c_{J} f(A) \le c_{J} f(B)$.
    \end{itemize}
\end{theorem}
\begin{proof}
    As $v$ ranges over $\V$, the elements $C=G_{J}(v)$ are exactly the
    $c_{J}$-closed elements, since $c_{J}G_{J}=G_{J}$ and $C=G_{J}F_{J}(C)$
    for closed $C$.

    If $(f,g)$ is an infomorphism, its law gives
    $S_{C}=\mathord{\downarrow}G_{I}g(v)$. Its join $f^{*}(C)$ thus
    belongs to $S_{C}$, giving the second condition. For $A\le B$, take
    $C=c_{J}f(B)$. The lower set $S_{C}$ contains $B$, hence also $A$, so
    $c_{J}f(A)\le C=c_{J}f(B)$. Closure continuity follows from
    Proposition~\ref{characterizations:prop:infomorphism-continuity}.

    Conversely, suppose the three conditions hold. Fix a $c_{J}$-closed
    $C\in\Y$. Since $f(A)\le C$ is equivalent to $c_{J}f(A)\le C$, the third
    condition makes $S_{C}$ a lower set. Write $D=\bigvee S_{C}=f^{*}(C)$.
    Taking $v=F_{J}(C)$ gives $G_{J}(v)=G_{J}F_{J}(C)=C$. The second
    condition at this $v$ therefore gives $f(D)=ff^{*}(C)\le C$, so
    $D\in S_{C}$, even if $D=\bot_{\X}$. The first condition gives
    $f(c_{I}(D))\le c_{J}f(D)\le C$, so $c_{I}(D)\in S_{C}$ and
    $c_{I}(D)\le D$. Extensivity now gives $c_{I}(D)=D$. For each $v\in\V$,
    take $C=G_{J}(v)$ and define $g(v)=F_{I}f^{*}G_{J}(v)=F_{I}(D)$. Then
    $G_{I}g(v)=c_{I}(D)=D$. For every $A\in\X$ we have
    \[
        (f(A),v)\in J\iff A\in S_{C}\iff A\le D\iff(A,g(v))\in I.
    \]
    This constructs the required companion.
\end{proof}

Even on a finite chain, any two of the three conditions can hold while
the inverse image of a target column fails to be a source column. In the
three cases below, $S_{0}$ has a greatest element that is not
$c_{I}$-closed, is empty, or fails to be a lower set, respectively.

\begin{example}[Independence of the completion conditions]
    \label{characterizations:ex:independent-completion-conditions}
    In each case, choose the source and target closures $c_{I}$ and $c_{J}$
    on the same finite chain $L$. For either closure $c$, use the context
    $(L,\Fix(c)^{\mathrm{op}},\le)$, where an object $A$ has attribute $u$
    exactly when $A\le u$ in $L$. Since $c(A)$ is the least closed element
    above $A$ in $L$, it is the greatest incident attribute in the reversed
    order. The greatest object with attribute $u$ is $u$ itself. Thus the
    extent closure sends $A$ to $c(A)$.
    \begin{enumerate}[label=\textup{(\roman*)},nosep]
        \item On $L=\{0<1\}$, set $c_{I}(0)=c_{I}(1)=1$ and take both
              $c_{J}$ and $f$ to be the identity map $1_{L}$.
              Then $f^{*}$ and $c_{J}f$ are also the identity, so the
              second and third conditions hold. The first fails at $0$, where
              $f(c_{I}(0))=1>0=c_{J}(f(0))$.
        \item On the same chain, take both closures to be the identity and
              set $f(0)=f(1)=1$. The first condition is then equality, and
              the third holds because $f$ is constant. For the second
              condition at $0$, the set $\{A\in L\mid f(A)\le 0\}$ is empty, so
              $f^{*}(0)=\bigvee\varnothing=0$ and $f(f^{*}(0))=1>0$.
        \item On $L=\{0<1<2\}$, again take both closures to be the identity.
              Set $f(0)=f(2)=0$ and $f(1)=1$. The first condition is again
              equality. For every $C\in L$, we have $f(2)=0\le C$, so
              $f^{*}(C)=2$ and $f(f^{*}(C))=0\le C$. The third condition
              fails because $1<2$ but $f(1)>f(2)$.
    \end{enumerate}
\end{example}

One can therefore test completion column by column. If every target
column pulls back to a principal ideal with a closed generator, applying
$F_{I}$ to each generator gives the value of the canonical companion
at the corresponding attribute.

\begin{corollary}[Principal-ideal completion criterion]
    \label{characterizations:cor:principal-ideal-completion}
    Let $(\X,\U,I)$ and $(\Y,\V,J)$ be lattice-theoretic contexts, and let
    $f\colon\X\to\Y$ be a map.  There exists a map $g\colon\V\to\U$ such
    that $(f,g)$ is an infomorphism if and only if, for every $v\in\V$,
    the inverse image $f^{-1}[\mathord{\downarrow}G_{J}(v)]$ is a principal
    ideal generated by a closed source extent $A_{v}$; equivalently,
    \begin{equation}
        \label{characterizations:eq:closed-principal-generators}
        c_{I}(A_{v})=A_{v},
        \qquad
        f^{-1}[\mathord{\downarrow}G_{J}(v)]
        =\mathord{\downarrow}A_{v}.
    \end{equation}
    In this case, $A_{v}=f^{*}G_{J}(v)$, and the map
    $g_{0}\colon\V\to\U$ defined by $g_{0}(v)=F_{I}(A_{v})$ is a
    companion of $f$.
\end{corollary}
\begin{proof}
    For any companion $g$, the column at $v$ pulls back to
    $\mathord{\downarrow}G_{I}g(v)$ by the infomorphism law.
    Conversely, a closed generator $A_{v}$ represents that inverse image
    by the column of $F_{I}(A_{v})$. Its join is $f^{*}G_{J}(v)=A_{v}$.
\end{proof}

The same criterion has an adjoint formulation after normalizing the target.
Here the domain remains the whole source lattice, not just its closed
elements.

\begin{corollary}[Normalized adjoint completion criterion]
    \label{characterizations:cor:normalized-adjoint-completion}
    Let $(\X,\U,I)$ and $(\Y,\V,J)$ be lattice-theoretic contexts.
    Give the lattice of closed target extents
    $\Fix(c_{J})$ its inherited order.
    For $f\colon\X\to\Y$, put $q=c_{J}f\colon\X\to\Fix(c_{J})$.
    Then $f$ admits an attribute companion if and only if $q$ preserves
    arbitrary joins into $\Fix(c_{J})$ and $qc_{I}=q$.
    In this case, the right adjoint of $q$ is
    \begin{equation}
        \label{characterizations:eq:normalized-completion-right-adjoint}
        h\colon\Fix(c_{J})\to\X,\qquad h(B)=f^{*}(B),
    \end{equation}
    and every value of $h$ is $c_{I}$-closed.
\end{corollary}
\begin{proof}
    For $B\in\Fix(c_{J})$, the condition $A\in S_{B}$ is equivalent
    to $q(A)\le B$, since $B$ is closed.
    The elements $G_{J}(v)$ are precisely these closed elements $B$,
    since $G_{J}(v)$ is closed and $B=G_{J}F_{J}(B)$.

    \emph{Necessity.} Suppose $f$ admits an attribute companion. By
    Corollary~\ref{characterizations:cor:principal-ideal-completion},
    each $S_{B}$ is a principal ideal with a $c_{I}$-closed generator
    $h(B)$. Its generator is its join, so $h(B)=\bigvee S_{B}=f^{*}(B)$.
    Thus $q(A)\le B$ if and only if $A\le h(B)$. It follows that
    $q\dashv h$, so $q$ preserves arbitrary joins into $\Fix(c_{J})$
    and is therefore monotone. To prove $qc_{I}=q$, take $B=q(A)$.
    Adjunction gives $A\le h(q(A))$. Since $h(q(A))$ is closed,
    $c_{I}(A)\le h(q(A))$. Applying adjunction again gives
    $q(c_{I}(A))\le q(A)$. The reverse inequality follows by applying
    $q$ to $A\le c_{I}(A)$.

    \emph{Sufficiency.} Suppose $q$ preserves arbitrary joins into
    $\Fix(c_{J})$ and $qc_{I}=q$. By the complete-lattice adjoint
    criterion
    \cite[Prop.~4(2)]{characterizations:erne-1993-primer-galois-connections},
    $q$ has a right adjoint $h$. Fix $B\in\Fix(c_{J})$.
    Since $h(B)\le h(B)$, adjunction gives $q(h(B))\le B$. Evaluating
    $qc_{I}=q$ at $h(B)$ now gives $q(c_{I}(h(B)))=q(h(B))\le B$.
    By adjunction, $c_{I}(h(B))\le h(B)$, and extensivity gives the
    reverse inequality. Thus $h(B)$ is $c_{I}$-closed. For every $A\in\X$,
    closedness of $B$ and the adjunction $q\dashv h$ give
    \[
        A\in S_{B}\iff f(A)\le B\iff q(A)\le B\iff A\le h(B).
    \]
    Hence $S_{B}=\mathord{\downarrow}h(B)$ and
    $f^{*}(B)=\bigvee S_{B}=h(B)$. The principal-ideal criterion now
    gives an attribute companion for $f$.
\end{proof}

Joins in $\Fix(c_{J})$ are obtained by closing ambient joins. In particular,
the empty-join condition is $q(\bot_{\X})=c_{J}(\bot_{\Y})$.
The equality $qc_{I}=q$ gives the unique factorization $c_{J}f=\bar{q}\,c_{I}$,
where $\bar{q}$ is the restriction of $q$ to $\Fix(c_{I})$.
Since $c_{I}$ is left adjoint to the inclusion of its fixed points, it
preserves joins into $\Fix(c_{I})$. Thus $q$ preserves joins
if and only if $\bar{q}$ preserves joins between the two closed lattices:
for closed inputs their join is the closure of the ambient join.
With identity closures this recovers the classical residuation criterion
\cite{blyth-janowitz}.
Example~\ref{characterizations:ex:bitopological-open-closed}
applies the factorization to a map between lattices of open sets.

On the underlying carrier sets, completion is equivalent to the
scale-measure condition of \Cref{sec:related}. Achache and Sangalli's
Theorem~1 relates continuous maps into a lattice with principal ideals
as closed sets to residuated maps from the lattice of closed sets
\cite{achache-sangalli-1992}. Here the relevant closed sets can be
computed explicitly.

\Needspace{6\baselineskip}
\begin{proposition}[Completion on underlying closure spaces]
    \label{characterizations:prop:underlying-closure-completion}
    Let $(\X,\U,I)$ and $(\Y,\V,J)$ be lattice-theoretic contexts.
    Their underlying ordinary contexts are $(|\X|,|\U|,I)$ and
    $(|\Y|,|\V|,J)$, respectively, with the same incidence relations.
    The extent closures on their object sets are
    \begin{equation}
        \label{characterizations:eq:underlying-set-extent-closures}
        \begin{aligned}
            \widehat{c}_{I}(S) & =\mathord{\downarrow}c_{I}(\bigvee S)
                               &
                               & (S\subseteq|\X|),                     \\
            \widehat{c}_{J}(T) & =\mathord{\downarrow}c_{J}(\bigvee T)
                               &
                               & (T\subseteq|\Y|).
        \end{aligned}
    \end{equation}
    An arbitrary map $f\colon\X\to\Y$ admits an attribute companion
    if and only if
    \begin{equation*}
        f[\widehat{c}_{I}(S)]\subseteq\widehat{c}_{J}(f[S])
        \qquad\text{for every }S\subseteq|\X|.
    \end{equation*}
    Equivalently, $f$ is a scale measure between the underlying ordinary
    contexts.
\end{proposition}
\begin{proof}
    In the source context, the common attributes of $S$ form the row
    of $\bigvee S$, since each
    column is a lower set closed under arbitrary joins. This row has
    greatest attribute $u=F_{I}(\bigvee S)$. An object has all the
    attributes in the row exactly when it has $u$, since its own row is
    a lower set. Thus $\widehat{c}_{I}(S)$ is the column
    $I^{-1}(u)=\mathord{\downarrow}G_{I}(u)
        =\mathord{\downarrow}c_{I}(\bigvee S)$, also for $S=\varnothing$.
    The same calculation gives $\widehat{c}_{J}$.

    It follows that every ordinary source extent has the form
    $\mathord{\downarrow}C$ with $c_{I}(C)=C$. Conversely, for each such
    $C$, the attribute $F_{I}(C)$ has column
    $I^{-1}(F_{I}(C))=\mathord{\downarrow}G_{I}F_{I}(C)
        =\mathord{\downarrow}C$, so this ideal is an ordinary extent.

    By Ern\'e \cite[Lemma~3.1(b),(e)]{erne-contexts}, the stated
    inclusion holds for every $S$ if and only if the inverse image
    of each target column is a source extent. The column of $v\in\V$ is
    $J^{-1}(v)=\mathord{\downarrow}G_{J}(v)$. Its inverse image is a
    source extent precisely when it equals $\mathord{\downarrow}A_{v}$
    for some $A_{v}\in\X$ with $c_{I}(A_{v})=A_{v}$. By
    Corollary~\ref{characterizations:cor:principal-ideal-completion},
    condition \eqref{characterizations:eq:closed-principal-generators}
    for every $v$ is equivalent to the existence of an attribute companion.
\end{proof}

The closed-inverse-image argument is the ordinary closure-space case of
\cite[Lemma~4.1]{characterizations:shen-zhang-2013-concept-functors}.
This set-level continuity condition is stronger than the lattice inequality
$fc_{I}\le c_{J}f$. In Example~%
\ref{characterizations:ex:independent-completion-conditions}(ii),
the source and target are both $(L,L^{\mathrm{op}},\le)$ for $L=\{0<1\}$,
with incidence $A\le u$ in $L$. Here $c_{I}=c_{J}=1_{L}$.
The constant map $f(A)=1$ satisfies the lattice inequality
but violates set-level continuity at $S=\varnothing$, since
$\widehat{c}_{I}(\varnothing)=\{0\}$ gives
$f[\widehat{c}_{I}(\varnothing)]=\{1\}$, whereas
$\widehat{c}_{J}(f[\varnothing])=\{0\}$.

To test a prescribed attribute map $g\colon\V\to\U$, apply the object-side
criterion to the transposed contexts in reverse order. Transposing the cases
of Example~\ref{characterizations:ex:independent-completion-conditions}
also shows that the attribute-side conditions are independent.

\begin{theorem}[Attribute-side completion criterion]
    \label{characterizations:thm:infomorphism-characterization-dual}
    Let $(\X,\U,I)$ and $(\Y,\V,J)$ be lattice-theoretic contexts, and let
    $g\colon \V\to \U$ be a map between complete lattices.
    There exists a map $f\colon \X\to \Y$ such that $(f,g)$ is an infomorphism
    if and only if the following conditions are satisfied:
    \begin{itemize}
        \item $g$ is closure-continuous with respect to the attribute-closure
              operators $d_{J}$ and $d_{I}$.
        \item For every $A \in \X$,
              $gg^{*}(F_{I}(A)) \le F_{I}(A)$.
        \item For all $v,o\in\V$, if $v\le o$ then
              $d_{I}g(v) \le d_{I}g(o)$.
    \end{itemize}
\end{theorem}

\begin{proof}
    Apply Theorem~\ref{characterizations:thm:infomorphism-characterization}
    to the transposed contexts
    $(\V,\Y,J^{\mathsf{T}})$ and $(\U,\X,I^{\mathsf{T}})$.
    Their Galois maps are $G_{J},F_{J}$ and $G_{I},F_{I}$, respectively.
    The converse construction gives
    \begin{equation*}
        f = G_{J} \circ g^{*} \circ F_{I}.\qedhere
    \end{equation*}
\end{proof}

Dually, the second condition is equivalently $gg^{*}(u)\le u$ for every
$d_{I}$-closed $u\in\U$. The identity $F_{I}G_{I}F_{I}=F_{I}$
makes each $F_{I}(A)$ closed, while every closed $u$ equals $F_{I}(A)$
for $A:=G_{I}(u)$.

The normalized components of an infomorphism depend only on the closure
classes of their inputs.

\begin{lemma}[Closure invariance of normalized components]
    \label{characterizations:lem:f-g-closure-closure}
    Let $(f,g)$ be an infomorphism from the lattice-theoretic context
    $(\X,\U,I)$ to $(\Y,\V,J)$.  Then the following identities hold on
    $\X$ and $\V$, respectively:
    \begin{equation*}
        c_{J}f = c_{J}fc_{I},
        \qquad d_{I}g = d_{I}gd_{J}.
    \end{equation*}
\end{lemma}
\begin{proof}
    Apply $qc_{I}=q$ from
    Corollary~\ref{characterizations:cor:normalized-adjoint-completion}
    to $f$, then to $g$ between the transposed contexts.
\end{proof}

To describe the canonical companion, call an attribute-side map
$g\colon\V\to\U$
\emph{intent-normalized} when $d_{I}g=g$, and call an object-side map
$f\colon\X\to\Y$ \emph{extent-normalized} when $c_{J}f=f$.

\begin{proposition}[Normalization of companion maps]
    \label{characterizations:prop:normalization-of-companions}
    If $(f,g_{0})\colon(\X,\U,I)\to(\Y,\V,J)$ is an infomorphism, then
    \begin{equation}
        \label{characterizations:eq:companion-intent-normalization}
        F_{I}f^{*}G_{J}=d_{I}g_{0}.
    \end{equation}
    Consequently $(f,d_{I}g_{0})$ is an infomorphism with exactly the
    same incidence behavior as $(f,g_{0})$, and it is intent-normalized.
    Dually, if $(f_{0},g)$ is an infomorphism, then
    \begin{equation}
        \label{characterizations:eq:companion-extent-normalization}
        G_{J}g^{*}F_{I}=c_{J}f_{0},
    \end{equation}
    so $(c_{J}f_{0},g)$ is its extent-normalized representative.
\end{proposition}

\begin{proof}
    Fix $v\in\V$.  By
    Proposition~\ref{characterizations:prop:inverse-fiber-join},
    \begin{equation*}
        f^{*}G_{J}(v)=G_{I}g_{0}(v).
    \end{equation*}
    Apply $F_{I}$ for the first identity. For $A\in\X$, incidence invariance
    \eqref{characterizations:eq:concept-functor-incidence-invariance} gives
    \begin{equation*}
        (A,d_{I}g_{0}(v))\in I
        \quad\Longleftrightarrow\quad (A,g_{0}(v))\in I.
    \end{equation*}
    Thus normalization preserves incidence; idempotence of $d_{I}$
    gives the fixed-point condition. Interchanging objects and attributes
    proves the second statement.
\end{proof}

The residual formula gives the unique intent-normalized companion of $f$.
Given any one companion $g_{0}$, all companions are obtained by choosing
$g(v)$ in the fiber $G_{I}^{-1}[\{G_{I}g_{0}(v)\}]$ for each $v$.
Indeed, equality of these generators is exactly equality of the pulled-back
columns. It is also equivalent to $d_{I}g=d_{I}g_{0}$, by
$G_{I}F_{I}G_{I}=G_{I}$. The object-side description is dual.

A finite context illustrates both the role of normalization and the
restriction of the residual bound to closed target extents.

\Needspace{6\baselineskip}
\begin{example}[Closed-extent bounds and distinct companions]
    \label{characterizations:ex:distinct-companions}
    Let $\X=\Y=L=\{0,p,q,a,1\}$, where
    $0<p<a<1$ and $0<q<a<1$, while $p$ and $q$ are incomparable.
    Thus $p\vee q=a$ and $p\wedge q=0$.
    Put $\U=\V=\{0<1\}$ and $I=J$, with
    \begin{equation*}
        (A,v)\in J
        \quad\Longleftrightarrow\quad v=0\ \text{or}\ A\le a.
    \end{equation*}
    Every fiber is a principal down-set, so this is a Galois ideal.
    Here $F_{J}(A)=1$ for $A\le a$ and $F_{J}(1)=0$, whereas
    $G_{J}(0)=1$ and $G_{J}(1)=a$.
    The extent closures coincide, $c_{I}=c_{J}$. The table gives $c_{I}$,
    the map $f\colon L\to L$, and its residual candidate:
    \begin{equation*}
        \begin{array}{c|ccccc}
            A        & 0 & p & q & a & 1 \\ \hline
            c_{I}(A) & a & a & a & a & 1 \\
            f(A)     & a & 0 & 0 & a & 1 \\
            f^{*}(A) & a & a & a & a & 1
        \end{array}
    \end{equation*}
    Indeed, for $C\in\{0,p,q\}$ the set
    $\{A\in L\mid f(A)\le C\}$ is $\{p,q\}$, whose join is $a$.
    For $C=a$ this set is $\{0,p,q,a\}$, and for $C=1$ it is $L$.

    Since $f(A)\le a$ if and only if $A\le a$, the pair
    $(f,1_{\V})$ is an infomorphism from this context to itself.
    The table gives $fc_{I}=c_{J}f=c_{I}$ and $ff^{*}(C)=C$ at both
    closed targets $C=a,1$. At $p$, however, $ff^{*}(p)=f(p\vee q)=a\not\le p$,
    even though the defining join is nonempty. Also $0<p$ but
    $f(0)=a>0=f(p)$, and $f(p\vee q)=a\ne 0=f(p)\vee f(q)$.

    The same context also exhibits nonuniqueness before normalization.
    The distinct maps $f$, $1_{L}$, and $c_{I}$ are object-side companions
    of $1_{\V}$, and all three have extent normalization $c_{I}$, because
    $c_{I}f=c_{I}1_{L}=c_{I}c_{I}=c_{I}$. For the attribute-side version,
    transpose the context by putting $K:=J^{\mathsf{T}}$ on $(\V,L)$.
    Then $(1_{\V},f)$, $(1_{\V},1_{L})$, and $(1_{\V},c_{I})$ are
    infomorphisms with the same prescribed object component.
    Their attribute components all normalize to $d_{K}=c_{I}$.
    Thus a nonmonotone companion and the identity have the same
    normalization, while the canonical companion $d_{K}$ is monotone but
    does not preserve the empty join, since $d_{K}(0)=a>0$.
\end{example}

The residual formulas explain why the canonical companion is monotone
even when another choice of companion reverses an inequality.

\Needspace{6\baselineskip}
\begin{proposition}[Monotonicity of canonical companions]
    \label{characterizations:prop:infomorphism-order-preserving}
    For any $f\colon\X\to\Y$, the map
    $F_{I} \circ f^{*} \circ G_{J}\colon\V\to\U$ is order-preserving.
    Dually, for any $g\colon\V\to\U$, the map
    $G_{J} \circ g^{*} \circ F_{I}\colon\X\to\Y$ is order-preserving.
\end{proposition}
\begin{proof}
    In each composite the residual candidate $f^{*}$ or $g^{*}$ is
    monotone.
    The Galois maps on either side of it are antitone, so the composite
    is monotone.
\end{proof}

For a prescribed join-homomorphism, closure continuity is the only
completion condition that needs to be checked.

\Needspace{6\baselineskip}
\begin{proposition}[Completion of join-homomorphisms]
    \label{characterizations:prop:join-homomorphism-completion}
    Let $(\X,\U,I)$ and $(\Y,\V,J)$ be lattice-theoretic contexts.
    \begin{enumerate}[label=\textup{(\roman*)},ref=\thetheorem(\roman*),nosep]
        \item\label{characterizations:prop:infomorphism-join-homomorphism-%
                  object-side}
              A join-homomorphism $f\colon\X\to\Y$ admits an attribute
              companion if and only if $fc_{I}\le c_{J}f$. In that case its
              canonical companion is the monotone map
              \begin{equation}
                  \label{characterizations:eq:object-join-completion}
                  g=F_{I}f^{*}G_{J}\colon\V\to\U.
              \end{equation}
        \item\label{characterizations:prop:infomorphism-join-homomorphism-%
                  attribute-side}
              A join-homomorphism $g\colon\V\to\U$ admits an object companion
              if and only if $gd_{J}\le d_{I}g$. In that case its canonical
              companion is the monotone map
              \begin{equation}
                  \label{characterizations:eq:attribute-join-completion}
                  f=G_{J}g^{*}F_{I}\colon\X\to\Y.
              \end{equation}
    \end{enumerate}
\end{proposition}
\begin{proof}
    Necessity in both parts follows from the closure continuity of the
    components of an infomorphism
    (Proposition~\ref{characterizations:prop:infomorphism-continuity}).
    For sufficiency in \textup{(i)}, suppose $fc_{I}\le c_{J}f$.
    Since $f$ preserves arbitrary joins, $f\dashv f^{*}$ by
    \eqref{characterizations:eq:residual-adjunction}. Thus
    $ff^{*}(C)\le C$ for every $C\in\Y$, and $c_{J}f$ is monotone.
    The object-side completion criterion now gives the canonical companion
    $F_{I}f^{*}G_{J}$, which is monotone by the preceding proposition.
    For \textup{(ii)}, apply \textup{(i)} to $g$ from the transposed target
    $(\V,\Y,J^{\mathsf{T}})$ to the transposed source $(\U,\X,I^{\mathsf{T}})$.
    Their extent closures are $d_{J}$ and $d_{I}$, respectively, and the
    companion formula becomes $G_{J}g^{*}F_{I}$.
\end{proof}

The identity on a complete lattice preserves arbitrary joins and is its
own right adjoint. Substituting it in either part gives the following
comparison.

\begin{corollary}[Infomorphisms with an identity component]
    \label{characterizations:cor:identity-component-completion}
    Compare the closure operators on the common lattice pointwise.
    \begin{enumerate}[label=\textup{(\roman*)},ref=\thetheorem(\roman*),nosep]
        \item
              \label[corollary]
              {characterizations:cor:infomorphism-identity-object-side}
              If $(\X,\U,I)$ and $(\X,\V,J)$ have the same object lattice and
              $c_{I}\le c_{J}$, the identity on $\X$ extends to the
              canonical infomorphism
              \begin{equation}
                  \label{characterizations:eq:identity-object-completion}
                  (1_{\X},F_{I}G_{J})\colon(\X,\U,I)\to(\X,\V,J).
              \end{equation}
        \item
              \label[corollary]
              {characterizations:cor:infomorphism-identity-attribute-side}
              If $(\X,\U,I)$ and $(\Y,\U,J)$ have the same attribute lattice
              and $d_{J}\le d_{I}$, the identity on $\U$ extends to the
              canonical infomorphism
              \begin{equation}
                  \label{characterizations:eq:identity-attribute-completion}
                  (G_{J}F_{I},1_{\U})\colon(\X,\U,I)\to(\Y,\U,J).
              \end{equation}
    \end{enumerate}
\end{corollary}

\Cref{characterizations:sec:structural-examples} gives an instance using two
closure operators on the same lattice. We now turn to the maps on formal
concepts induced by an infomorphism.

%% file: sections/parts/concept-lattice-adjunctions.tex
\subsection{Adjunctions between concept lattices}
\label{characterizations:sec:inf-ind-adj}

Let $(\X,\U,I)$ and $(\Y,\V,J)$ be lattice-theoretic contexts, and let
$\mathcal{C}$ and $\mathcal{K}$ denote their concept lattices, respectively.
For an infomorphism $(f,g)\colon(\X,\U,I)\to(\Y,\V,J)$, apply $f$ to
the extent of a source concept or $g$ to the intent of a target concept.
Generating a concept from each image gives the maps
\begin{equation}
    \label{characterizations:eq:concept-left-adjoint}
    \f \colon \mathcal{C}\to \mathcal{K},\qquad
    \f(A,u) := \bigl(c_{J}f(A),\, F_{J}f(A)\bigr)
\end{equation}
and
\begin{equation}
    \label{characterizations:eq:concept-right-adjoint}
    \p \colon \mathcal{K}\to \mathcal{C},\qquad
    \p(B,v) := \bigl(G_{I}g(v),\, d_{I}g(v)\bigr).
\end{equation}
The Galois identities make both pairs concepts. In the extent order,
the incidence law \eqref{characterizations:eq:infomorphism-law} gives
the following adjunction.
\begin{theorem}[Induced concept-lattice adjunction]
    \label{characterizations:thm:infomorphism-induced-adjunction}
    The maps $\f$ and $\p$ form an adjunction $\f\,\dashv\,\p$ between the
    concept lattices $\mathcal{C}$ and $\mathcal{K}$; that is, for all
    $(A,u)\in\mathcal{C}$ and $(B,v)\in\mathcal{K}$,
    \begin{equation}
        \label{characterizations:eq:concept-adjunction}
        \f(A,u)\le (B,v) \quad\Longleftrightarrow\quad (A,u)\le \p(B,v).
    \end{equation}
\end{theorem}
\begin{proof}
    For concepts $(A,u)$ and $(B,v)$, $B=G_{J}(v)$ is closed. Thus
    $\f(A,u)\le(B,v)$ is equivalent to $f(A)\le G_{J}(v)$. By the
    incidence law this says $A\le G_{I}g(v)$, which is precisely
    $(A,u)\le\p(B,v)$ in the extent order.
\end{proof}

The adjunction controls joins and meets of concepts without any
monotonicity assumption on $f$ or $g$.

\begin{corollary}[Preservation of joins and meets]
    \label{characterizations:cor:concept-adjoint-preservation}
    The induced maps $\f$ and $\p$ are monotone. The left adjoint $\f$
    preserves arbitrary joins, and the right adjoint $\p$ preserves
    arbitrary meets.
\end{corollary}

We can also retain closed extents and closed intents as separate carriers.
Each fixed-point lattice has the inherited order, with joins computed
by closing ambient joins. Restricting incidence gives the
\emph{concept context}
\begin{equation}
    \label{characterizations:eq:closed-concept-context}
    \bigl(\Fix(c_{I}),\Fix(d_{I}),
    I\cap(\Fix(c_{I})\times\Fix(d_{I}))\bigr)
\end{equation}
and the analogous context for $J$.  The restrictions of $F_{I}$ and $G_{I}$
are mutually inverse antitone maps, so the restricted relation is again a
Galois ideal.  The extent component of $\f$ and the intent
component of $\p$ are
\begin{equation}
    \label{characterizations:eq:closed-extent-map}
    \hat{\f}\colon \Fix(c_{I}) \to \Fix(c_{J}),
    \qquad
    \hat{\f}(A)=c_{J}f(A),
\end{equation}
and
\begin{equation}
    \label{characterizations:eq:closed-intent-map}
    \hat{\p}\colon \Fix(d_{J}) \to \Fix(d_{I}),
    \qquad
    \hat{\p}(v)=d_{I}g(v).
\end{equation}

\begin{proposition}[Infomorphism between concept contexts]
    \label{characterizations:prop:infomorphism-closed-extents-intents}
    The pair $(\hat{\f}, \hat{\p})$ is an infomorphism from the concept
    context of $(\X,\U,I)$ to the concept context of $(\Y,\V,J)$; explicitly,
    for every $A\in\Fix(c_{I})$ and $v\in\Fix(d_{J})$,
    \begin{equation}
        \label{characterizations:eq:closed-context-incidence}
        (\hat{\f}(A),v)\in J
        \quad\Longleftrightarrow\quad
        (A,\hat{\p}(v))\in I.
    \end{equation}
\end{proposition}
\begin{proof}
    By \eqref{characterizations:eq:concept-functor-incidence-invariance},
    replacing $f(A)$ by $c_{J}f(A)$ and $g(v)$ by $d_{I}g(v)$ in
    \eqref{characterizations:eq:infomorphism-law} preserves both incidences.
\end{proof}

The adjunction $\f\dashv\p$ and the infomorphism
$(\hat{\f},\hat{\p})$ thus describe the same construction in concept and
coordinate form. The following example computes both the companions on
the given carriers and their common action on closed extents.

\begin{example}[Two incidences for the same addition map]
    \label{characterizations:ex:addition-two-incidences}
    Give $\X=\{0,1,2\}^{2}$ the coordinatewise order and
    $\Y=\{0,1,2,3,4\}$ its usual order. Fix
    $f\colon\X\to\Y$, $f(x)=x_{1}+x_{2}$.
    In the order contexts $(L,L^{\mathrm{op}},\le)$ for
    $L=\X,\Y$, a companion at $v=1$ would have to represent the
    constraint $x_{1}+x_{2}\le 1$ by a single coordinatewise bound.
    The inverse image of the target column $\mathord{\downarrow}1$ is
    $f^{-1}[\mathord{\downarrow}1]=\{(0,0),(1,0),(0,1)\}$. This set
    omits the join $(1,1)$ of its two maximal elements, so it has no
    greatest element and cannot be a principal ideal.
    Equivalently, $f^{*}(1)=(1,1)$ and $ff^{*}(1)=2>1$.

    Now use $(L,L,\perp)$ for $L=\X,\Y$, with the original attribute
    order and $x\perp u$ when $x\wedge u=0$. In $\Y$ this means
    $\min(y,v)=0$, so every positive $v$ tests whether $y=0$. For any
    $t\colon\X\to\Y$, the inverse images of the target columns are
    \[
        t^{-1}[J^{-1}(v)]=
        \begin{cases}
            \X,            & v=0,       \\
            t^{-1}[\{0\}], & v=1,2,3,4.
        \end{cases}
    \]
    On the source, $x\perp u$ means $\min(x_{i},u_{i})=0$ in each
    coordinate. Thus $u_{i}>0$ requires $x_{i}=0$, while $u_{i}=0$
    leaves $x_{i}$ free. The possible columns are the whole grid,
    either coordinate axis, and the origin alone. Each is a principal
    ideal, and symmetry gives the same description of the rows.

    The infomorphism law requires the column of $g(v)$ to equal the
    indicated inverse image. Only $(0,0)$ represents the whole grid,
    so $g(0)=(0,0)$. At every positive $v$ we must represent the same
    set $t^{-1}[\{0\}]$. Hence $t$ admits a companion exactly when
    its zero set is one of the four source columns. For example,
    the zero set of $x\mapsto\min(x_{1},x_{2})$ is the union of the
    two axes, which is not one of the four columns.

    For addition, $x_{1}+x_{2}=0$ exactly at the origin. A source
    attribute singles out the origin precisely when both its coordinates
    are positive. Each of $g(1),\ldots,g(4)$ can therefore be any of
    $(1,1),(1,2),(2,1),(2,2)$, independently, giving $4^{4}=256$
    companions. Intent closure selects the greatest attribute with
    the same column, so all these companions normalize to the map
    sending $0$ to $(0,0)$ and every positive $v$ to $(2,2)$.

    The closed target extents are $0$ and $4$, the greatest elements
    of the columns $\{0\}$ and $\Y$, respectively. Thus $c_{J}$ sends
    every positive value to $4$. The induced map
    on closed source extents therefore sends $(0,0)$ to $0$ and
    $(2,0),(0,2),(2,2)$ to $4$. The inequality $ff^{*}(1)>1$ still
    holds, but the residual bound is required only at $0$ and $4$.
\end{example}

For the disjointness incidence, addition and the join-preserving map
$x\mapsto\max\{x_{1},x_{2}\}$ have the same zero set. They therefore
have the same companions and induce the same map on closed extents.

In the transposed context of
Example~\ref{characterizations:ex:distinct-companions}, the identity
is a join-preserving companion even though the normalized companion
fails to preserve the empty join. Can a prescribed join-preserving
object map admit companions while every choice fails to preserve joins?

Let $p\colon U\to V$ preserve arbitrary joins between complete lattices.
Use $V^{\mathrm{op}}$ as the object lattice of both contexts, with
attribute lattices $U$ and $V$, respectively. In the original order of
$V$, set
\[
    x\,I\,u\iff p(u)\le_{V}x,\qquad x\,J\,v\iff v\le_{V}x.
\]
The columns are principal ideals in $V^{\mathrm{op}}$. By adjunction,
the rows at $x$ are $\mathord{\downarrow}p^{*}(x)$ in $U$ and
$\mathord{\downarrow}x$ in $V$, so both relations are Galois ideals.
A map $g\colon V\to U$ is a companion of the identity exactly when
$p(g(v))=v$ for every $v$. Indeed, the incidence law says that
$p(g(v))$ and $v$ have the same upper bounds in $V$.

Thus a join-preserving companion would split $p$ in the category of
complete lattices and join-homomorphisms. By the characterization of
projective sup-lattices \cite[Propositions~2.2 and~2.4]{rump-projective},
$V$ is completely distributive if and only if every surjective
join-homomorphism onto $V$ splits in this category. The surjection
below has no right inverse preserving even binary joins.

\begin{example}[An identity map with no join-preserving companion]
    \label{characterizations:ex:diamond-companions}
    Let $E=\{0,1,2\}$, $U=\mathcal{P}(E)$, and let $V$ be the diamond
    $M_{3}$ consisting of $\varnothing$, the three singletons and $E$,
    ordered by inclusion. Define $p(S)=S$ for $|S|\le 1$ and $p(S)=E$
    otherwise. Since $p(S)$ is the least member of $V$ containing $S$,
    $p$ is left adjoint to inclusion and preserves arbitrary joins.

    Inclusion is a monotone companion. Each proper member of $V$ has just one
    preimage under $p$, so every companion fixes $\varnothing$ and
    the singletons. The preimages of $E$ are the three pairs and $E$
    itself. Any of them can serve as $g(E)$, giving exactly four companions.

    In $V$ any two distinct singletons join to $E$. Preserving just
    the joins of $\{0\}$ with $\{1\}$ and with $\{2\}$ would therefore
    force both $g(E)=\{0,1\}$ and $g(E)=\{0,2\}$ in $U$.
\end{example}

The four choices for $g(E)$ represent the same column, so intent
closure identifies all four companions. We now examine which
distinctions between infomorphisms survive passage to concept contexts.

%% file: sections/category-of-infomorphisms.tex
\section{The category of lattice-theoretic contexts and infomorphisms}
\label{characterizations:sec:category-of-infomorphisms}

We construct the concept-context functor and lift morphisms between its
values. Quotienting by its kernel gives an adjoint equivalence, which we
compare with powerset lifting and biextensional collapse of binary Chu
spaces. We retain the arbitrary-map convention of
Definition~\ref{characterizations:def:infomorphism}, essential for the
fullness of the Chu comparison below.

\subsection{The category \texorpdfstring{$\mathbf{LTInfo}$}{LTInfo}
    and the concept-context functor}
\label{characterizations:subsec:category-of-contexts}
\label{characterizations:subsec:functorial-properties-of-the-adjunction-%
    between-concept-lattices-and-galois-instances}
\label{characterizations:subsec:nature-of-the-functor-on-concept-contexts}

The Chu composition of two infomorphisms is
\begin{equation}
    \label{characterizations:eq:infomorphism-composition}
    (h,p)\circ(f,g)=(h\circ f,\,g\circ p).
\end{equation}
Indeed $(A,g(p(w)))\in I$ iff $(f(A),p(w))\in J$ iff $(h(f(A)),w)\in H$.
The identities are $(1_{\X},1_{\U})$ and associativity is componentwise.
Write $\mathbf{LTInfo}$ for this category.

\input{sections/parts/concept-context-functor.tex}
\input{sections/parts/concept-functor-fullness-nonfaithfulness.tex}
\input{sections/parts/quotient-category-equivalence.tex}

\subsection{Comparison with ordinary contexts and binary Chu spaces}
\label{characterizations:subsec:comparison-functors}

Write $\mathbf{Info}$ for the category of ordinary contexts $(X,U,I)$
with $I\subseteq X\times U$. A morphism $(a,b)$ to $(Y,V,J)$ consists
of functions $a\colon X\to Y$ and $b\colon V\to U$ satisfying
\eqref{characterizations:eq:infomorphism-law} on the underlying sets
\cite[Definition~103]{verified:ganter-wille-2024-fca}.
We use the object-covariant convention for infomorphisms of
classifications \cite{characterizations:barwise-seligman-1997}.
Reversing the arrows gives the dual category.

The power-context construction
\cite[Section~3]{characterizations:FCA_Latt_Theor} assigns
\begin{equation}
    \label{characterizations:eq:powerset-lift-object}
    F_{L}(X,U,I)=(\mathcal{P}(X),\mathcal{P}(U),I^{\mathcal{P}}),
    \qquad (A,u)\in I^{\mathcal{P}}\iff A\times u\subseteq I.
\end{equation}
Each fiber is a lower set closed under arbitrary unions. The Galois
maps take a set of objects to their common attributes and a set of
attributes to their common objects. On morphisms, let
$F_{L}(a,b)=(a_{\#},b_{\#})$ act by direct image in each component.

\begin{proposition}[Faithfulness of the powerset lift]
    \label{characterizations:prop:powerset-lifting-functor}
    The powerset lift $F_{L}\colon\mathbf{Info}\to\mathbf{LTInfo}$
    is a faithful functor.
\end{proposition}
\begin{proof}
    The condition $A\times b[v]\subseteq I$ means $(x,b(\beta))\in I$
    for every $x\in A$ and $\beta\in v$. This is equivalent to
    $(a(x),\beta)\in J$ for the same pairs, or $a[A]\times v\subseteq J$.
    Direct images preserve identities and composition. Evaluating the two
    components on singletons recovers both point maps.
\end{proof}

A join-preserving map between powersets can send a singleton to a
nonsingleton. Total incidence allows such a map as a component.

\begin{example}[The powerset lift is not full]
    \label{characterizations:ex:powerset-lifting-not-full}
    Take $X=\{x\}$, $Y=\{y_{0},y_{1}\}$, $U=\{u\}$ and $V=\{v\}$,
    with total incidence in both contexts. The lifted relations are
    also total. Let $H$ and $q$ send the empty set to itself and put
    $H(\{x\})=Y$ and $q(\{v\})=\{u\}$. This pair is an infomorphism
    between the lifts and both components preserve all unions.
    No point map induces $H$, since $H(\{x\})$ has two elements.
\end{example}

A binary Chu space $(X,r,U)$ encodes an ordinary context by its
characteristic function $r\colon X\times U\to\{0,1\}$. A Chu transform
$(a,b)$ to $(Y,s,V)$ satisfies $r(x,b(v))=s(a(x),v)$ for all $x,v$
\cite{characterizations:pratt-1999-representational,
    characterizations:abramsky-2009-big-toy-models}.
This gives an isomorphism $\mathbf{Info}\cong\mathbf{Chu}_{2}$.
For a lattice-theoretic context put
$\mathsf{U}(\X,\U,I)=(|\X|,\chi_{I},|\U|)$ and
$\mathsf{U}(f,g)=(f,g)$.

\begin{proposition}[Full and faithful Chu comparison]
    \label{characterizations:prop:underlying-binary-chu-functor}
    Forgetting the lattice orders defines a full and faithful functor
    $\mathsf{U}\colon\mathbf{LTInfo}\to\mathbf{Chu}_{2}$.
\end{proposition}
\begin{proof}
    The Chu equation is precisely the incidence law. Every such pair
    is allowed because the components are arbitrary functions.
    Keeping both functions unchanged preserves identities and
    composition and gives faithfulness.
\end{proof}

Thus $\mathbf{LTInfo}$ is equivalent to the full subcategory on the
image of $\mathsf{U}$. The composite $\mathsf{U} F_{L}$ uses powerset
carriers, while the isomorphism above keeps the original sets.

On underlying Chu spaces, the concept-context construction identifies
duplicated incidence rows and columns. This is biextensional
collapse~\cite[Section 2.1.1]
{characterizations:hughes-2003-biextensional}.
As in \Cref{characterizations:subsec:context-concept-quotient-category},
each row class has the unique closed representative $c_{I}(A)$ and each
column class the representative $d_{I}(u)$. Incidence invariance
identifies the resulting
Chu space with $\mathsf{U}\Phi(\X,\U,I)$. Under this identification, the
induced maps on classes are exactly the closed component maps of $\Phi$.
Consequently, $\sim$ records equality of the induced maps on the collapsed
carriers.

Theorem~\ref{characterizations:thm:infomorphism-induced-adjunction}
applies even to morphisms outside the image of $F_{L}$. We next compute
the induced adjunctions for closure-system contexts.

%% file: sections/parts/concept-context-functor.tex
Write $\Phi(\X,\U,I)$ for the concept context
\eqref{characterizations:eq:closed-concept-context} and put
$\Phi(f,g)=(\hat{\f},\hat{\p})$ as in
\eqref{characterizations:eq:closed-extent-map} and
\eqref{characterizations:eq:closed-intent-map}.

\begin{theorem}[The concept-context functor]
    \label{characterizations:thm:concept-context-functor}
    \label{characterizations:prop:composition-on-concepts}
    These assignments define a
    functor $\Phi\colon\mathbf{LTInfo}\to\mathbf{LTInfo}$ whose values
    are concept contexts. For composable infomorphisms $(f,g)$ and
    $(h,p)$,
    \begin{equation}
        \label{characterizations:eq:concept-composition}
        \Phi(h,p)\circ\Phi(f,g)
        =\Phi\bigl((h,p)\circ(f,g)\bigr).
    \end{equation}
\end{theorem}
\begin{proof}
    Proposition~%
    \ref{characterizations:prop:infomorphism-closed-extents-intents}
    gives the morphisms, and closure fixes the inputs of each identity.
    For an intermediate context $J$ and final context $K$,
    Lemma~\ref{characterizations:lem:f-g-closure-closure} gives
    \[
        c_{K}hc_{J}f=c_{K}hf,\qquad
        d_{I}gd_{J}p=d_{I}gp.
    \]
    Restricting to closed inputs gives the required components in the
    order prescribed by \eqref{characterizations:eq:infomorphism-composition}.
\end{proof}

%% file: sections/parts/concept-functor-fullness-nonfaithfulness.tex
Distinct arrows may agree on closed carriers even when incidence is proper.

\begin{example}[The concept-context functor is not faithful]
    \label{characterizations:ex:concept-functor-not-faithful}
    Let $L=\{0<1<2\}$ be the three-element chain, put $\X=\U=L$, and
    define
    \begin{equation}
        \label{characterizations:eq:concept-nonfaithful-incidence}
        (A,u)\in I
        \quad\Longleftrightarrow\quad A=0\text{ or }u=0.
    \end{equation}
    Every fiber is either $\{0\}$ or $L$, so $I$ is a Galois ideal.
    By symmetry $G_{I}=F_{I}$ and $d_{I}=c_{I}$. Their values are
    \begin{align}
        F_{I}(0) & =2, & F_{I}(1)=F_{I}(2) & =0,
        \label{characterizations:eq:concept-nonfaithful-galois-maps} \\
        c_{I}(0) & =0, & c_{I}(1)=c_{I}(2) & =2.
        \label{characterizations:eq:concept-nonfaithful-closure}
    \end{align}
    Consider the two pairs
    \begin{equation}
        \label{characterizations:eq:concept-nonfaithful-morphisms}
        (f_{0},g_{0})=(1_{L},1_{L}),\qquad(f_{1},g_{1})=(c_{I},1_{L}).
    \end{equation}
    They differ at $1$. Both are infomorphisms since $c_{I}(A)=0$ iff $A=0$,
    giving
    \begin{equation}
        \label{characterizations:eq:concept-nonfaithful-law}
        (c_{I}(A),u)\in I\iff(A,u)\in I.
    \end{equation}
    On the closed carriers $A,u\in\{0,2\}$, however,
    \begin{align}
        c_{I}f_{i}(A)     & =A,\qquad d_{I}g_{i}(u)=u\quad(i=0,1),
        \label{characterizations:eq:concept-nonfaithful-images}    \\
        \Phi(f_{0},g_{0}) & =\Phi(f_{1},g_{1})
        =(1_{\{0,2\}},1_{\{0,2\}}).
        \label{characterizations:eq:concept-nonfaithful-equality}
    \end{align}
\end{example}

Nonfaithfulness here requires neither total incidence nor collapse to a
single closed element. For fullness, we extend a morphism between closed
carriers by closing its inputs.

\begin{proposition}[Fullness of the concept-context functor]
    \label{characterizations:prop:concept-functor-full}
    The functor $\Phi\colon\mathbf{LTInfo}\to\mathbf{LTInfo}$ is full.
\end{proposition}
\begin{proof}
    For $(\alpha,\beta)\colon\Phi(\X,\U,I)\to\Phi(\Y,\V,J)$, define
    $f(A)=\alpha c_{I}(A)$ and $g(v)=\beta d_{J}(v)$, viewed in the
    ambient lattices. Incidence invariance and the given morphism law give
    \[
        (f(A),v)\in J
        \Leftrightarrow (\alpha c_{I}(A),d_{J}(v))\in J
        \Leftrightarrow (c_{I}(A),\beta d_{J}(v))\in I
        \Leftrightarrow (A,g(v))\in I.
    \]
    On closed inputs these maps agree with $\alpha,\beta$, whose values
    are already closed. Hence $\Phi(f,g)=(\alpha,\beta)$.
\end{proof}

The construction gives one lift of each morphism between concept
contexts. The two endomorphisms in
Example~\ref{characterizations:ex:concept-functor-not-faithful}
are distinct lifts of the same identity morphism.

%% file: sections/parts/quotient-category-equivalence.tex
\subsection{Quotient category and adjoint equivalence}
\label{characterizations:subsec:context-concept-quotient-category}

Let $\mathbf{LTInfoCon}$ be the full subcategory of $\mathbf{LTInfo}$
consisting of contexts $(\X,\U,I)$ for which
$c_{I}=1_{\X}$ and $d_{I}=1_{\U}$.
Thus all carrier elements are closed, and every concept context belongs
to this subcategory. Write
\begin{equation}
    \label{characterizations:eq:concept-inclusion-corestriction}
    \iota\colon\mathbf{LTInfoCon}\hookrightarrow\mathbf{LTInfo},
    \qquad
    P\colon\mathbf{LTInfo}\to\mathbf{LTInfoCon}
\end{equation}
for the inclusion and the functor obtained by restricting the codomain
of $\Phi$, respectively.  Thus $\Phi=\iota P$ and
$P\iota=1_{\mathbf{LTInfoCon}}$. To see why the inclusion has neither
adjoint, consider what a left or right adjoint would require of the
one-element concept context.

\begin{example}[Failure of adjunction before quotienting]
    \label{characterizations:ex:concept-inclusion-no-adjunction}
    Let $L=\{0<1\}$ and consider the contexts
    \begin{equation}
        \label{characterizations:eq:adjunction-counterexample-contexts}
        \mathbb{T}:=(L,L,L\times L),
        \qquad
        \mathbb{S}:=(\{1\},\{1\},\{(1,1)\}).
    \end{equation}
    Both relations are total, so every pair of functions of the required
    types is an infomorphism. In either direction between $\mathbb{T}$
    and $\iota\mathbb{S}$, the map from $L$ to the singleton is unique
    and the other map has two choices. Hence
    \begin{equation}
        \label{characterizations:eq:adjunction-counterexample-hom-sets}
        |\operatorname{Hom}(\mathbb{T},\iota\mathbb{S})|
        =|\operatorname{Hom}(\iota\mathbb{S},\mathbb{T})|=2
        \quad\text{in }\mathbf{LTInfo}.
    \end{equation}
    In $\mathbf{LTInfoCon}$, however, $\mathbb{S}$ is both terminal and
    initial. The unique arrow to it must select the attribute incident
    with every object, namely $F_{I}(\top_{\X})=\bot_{\U}$.
    Dually, the unique arrow from it selects $G_{I}(\top_{\U})=\bot_{\X}$.
    Here uniqueness follows because $F_{I}$ and $G_{I}$ are mutually
    inverse antitone maps. If $\iota$ had a left adjoint, it would
    preserve the terminal object, and if it had a right adjoint, it
    would preserve the initial object. The two counts above exclude both.
\end{example}

The obstruction concerns the unrestricted inclusion. On the full
subcategory with distinct incidence columns, closing only the object
carrier gives a reflection; the dual restriction gives a coreflection.
The subscripts $\mathrm{r}$ and $\mathrm{s}$ below refer to right faithfulness
(distinct columns) and separability (distinct rows), respectively.

\begin{proposition}[Adjunctions under one-sided closedness]
    \label{characterizations:prop:one-sided-concept-adjunctions}
    Let $\mathbf{LTInfo}_{\mathrm{r}}$ and
    $\mathbf{LTInfo}_{\mathrm{s}}$ be the full subcategories of
    $\mathbf{LTInfo}$ defined, respectively, by $d_{I}=1_{\U}$ and
    $c_{I}=1_{\X}$ on every object. In each subcategory, the morphisms
    are all infomorphisms between the selected objects.
    Denote the restricted concept functors
    by $P_{\mathrm{r}}$ and $P_{\mathrm{s}}$, and the inclusions of
    $\mathbf{LTInfoCon}$ by $\iota_{\mathrm{r}}$ and
    $\iota_{\mathrm{s}}$. Then
    \begin{equation}
        \label{characterizations:eq:one-sided-concept-adjunctions}
        P_{\mathrm{r}}\dashv\iota_{\mathrm{r}},
        \qquad \iota_{\mathrm{s}}\dashv P_{\mathrm{s}}.
    \end{equation}
    The first adjunction has unit
    $(c_{I},1_{\U})\colon\mathbb{K}\to\iota_{\mathrm{r}}P_{\mathrm{r}}
        \mathbb{K}$ and identity counit. The second has identity unit and
    counit $(1_{\X},d_{I})\colon\iota_{\mathrm{s}}P_{\mathrm{s}}
        \mathbb{K}\to\mathbb{K}$.
\end{proposition}
\begin{proof}
    If $d_{I}=1_{\U}$, the concept context of $\mathbb{K}$ has carriers
    $(\Fix(c_{I}),\U)$. Incidence invariance makes
    $(c_{I},1_{\U})$ an infomorphism. For an infomorphism
    $(f,g)\colon\mathbb{K}\to\iota_{\mathrm{r}}\mathbb{H}$ with
    $\mathbb{H}$ a concept context,
    Lemma~\ref{characterizations:lem:f-g-closure-closure} gives $fc_{I}=f$
    because the target extent closure is the identity. Hence
    $(f,g)$ factors through $(c_{I},1_{\U})$ as
    $(f|_{\Fix(c_{I})},g)$. This factor is unique: $c_{I}$ is onto
    $\Fix(c_{I})$ and the attribute component of the unit is the
    identity. The counit is the identity since
    $P_{\mathrm{r}}\iota_{\mathrm{r}}=1$.

    If $c_{I}=1_{\X}$, the concept context has carriers
    $(\X,\Fix(d_{I}))$, and $(1_{\X},d_{I})$ is an infomorphism.
    For $(f,g)\colon\iota_{\mathrm{s}}\mathbb{H}\to\mathbb{K}$,
    the same lemma gives $gd_{I}=g$ because the source intent closure
    is the identity. The unique factor through $(1_{\X},d_{I})$ is
    $(f,g|_{\Fix(d_{I})})$, and the unit is the identity.
\end{proof}

The condition $d_{I}=1_{\U}$ is equivalent to distinct incidence columns:
equal columns have equal $G_{I}$-values and hence equal $d_{I}$-values;
conversely, the columns of $u$ and $d_{I}(u)$ always agree. Dually,
$c_{I}=1_{\X}$ is equivalent to distinct rows. On underlying Chu spaces,
the first adjunction is the closed-representative form of the reflection
from extensional to biextensional spaces
\cite[Proposition 2.2]{characterizations:abramsky-2009-big-toy-models};
the second is its transpose. These restrictions leave the obstruction
in Example~\ref{characterizations:ex:concept-inclusion-no-adjunction}
unchanged, since its two-element total context satisfies neither one.
We now identify morphisms that $P$ sends to the same pair of closed maps
without imposing either restriction.

For parallel infomorphisms $(f,g)$ and $(h,p)$ from
$\mathbb{K}=(\X,\U,I)$ to $\mathbb{L}=(\Y,\V,J)$, define
\begin{equation}
    \label{characterizations:eq:concept-kernel-equivalence}
    (f,g)\sim(h,p)
    \quad\Longleftrightarrow\quad
    c_{J}f=c_{J}h\ \text{ and }\ d_{I}g=d_{I}p.
\end{equation}
Either equality alone suffices. Indeed, $c_{J}f=c_{J}h$ means that
$f(A)$ and $h(A)$ have identical rows for every $A$. By the two
infomorphism laws, this is equivalent to $g(v)$ and $p(v)$ having
identical columns for every $v$, that is, to $d_{I}g=d_{I}p$.

\begin{proposition}[The congruence determined by the concept functor]
    \label{characterizations:prop:concept-kernel-congruence}
    For parallel infomorphisms $(f,g)$ and $(h,p)$,
    \begin{equation}
        \label{characterizations:eq:concept-kernel-image-equality}
        (f,g)\sim(h,p)
        \quad\Longleftrightarrow\quad P(f,g)=P(h,p).
    \end{equation}
    Moreover, $\sim$ is a congruence: composing equivalent morphisms
    yields equivalent composites whenever the compositions are defined.
\end{proposition}
\begin{proof}
    Restriction to closed inputs gives the forward implication. For
    the converse, evaluate the equal closed maps at $c_{I}(A)$ and
    $d_{J}(v)$. Lemma~\ref{characterizations:lem:f-g-closure-closure}
    identifies the results with the normalized maps at $A$ and $v$.
    Functoriality of $P$ now gives compatibility with composition.
\end{proof}

We can therefore form the quotient category $\mathbf{LTInfo}/{\sim}$.
Its objects are the original contexts, and its morphisms are equivalence
classes of infomorphisms, with
\begin{equation}
    \label{characterizations:eq:concept-quotient-composition}
    [h,p]\circ[f,g]=[h\circ f,g\circ p],
    \qquad
    1_{(\X,\U,I)}=[1_{\X},1_{\U}].
\end{equation}
Let $\pi\colon\mathbf{LTInfo}\to\mathbf{LTInfo}/{\sim}$ be the quotient
functor.  The functor $P$ factors through it as
\begin{equation}
    \label{characterizations:eq:concept-quotient-factorization}
    P=\overline{P}\pi,\qquad
    \overline{P}\colon\mathbf{LTInfo}/{\sim}\to\mathbf{LTInfoCon},
    \qquad
    \overline{P}([f,g])=P(f,g).
\end{equation}

The section $\overline{\iota}:=\pi\iota$ supplies the quasi-inverse.

\begin{theorem}[Adjoint equivalence with concept contexts]
    \label{characterizations:thm:concept-quotient-adjoint-equivalence}
    \label{characterizations:prop:concept-quotient-full-faithful}
    The functors
    \begin{equation}
        \label{characterizations:eq:concept-quotient-equivalence-functors}
        \overline{P}\colon\mathbf{LTInfo}/{\sim}\to\mathbf{LTInfoCon},
        \qquad
        \overline{\iota}\colon\mathbf{LTInfoCon}\to\mathbf{LTInfo}/{\sim}
    \end{equation}
    form an adjoint equivalence $\overline{P}\dashv\overline{\iota}$.
    The counit is the identity, and the unit identifies each context with
    its concept context in the quotient category.
\end{theorem}
\begin{proof}
    By construction $\overline{P}$ is faithful, and it is full by
    Proposition~\ref{characterizations:prop:concept-functor-full}.
    Since $P\iota=1$, we have $\overline{P}\,\overline{\iota}=1$.
    For $\mathbb{K}=(\X,\U,I)$, let $j_{\X},j_{\U}$ denote the
    inclusions of the closed elements. Incidence invariance gives
    $r=(c_{I},j_{\U})\colon\mathbb{K}\to\iota P\mathbb{K}$ and
    $s=(j_{\X},d_{I})\colon\iota P\mathbb{K}\to\mathbb{K}$.
    The two maps split the idempotent $(c_{I},d_{I})$, since $rs=1$ and
    $sr=(c_{I},d_{I})\sim 1_{\mathbb{K}}$.
    Thus the unit $[r]$ has inverse $[s]$. Its image under $\overline{P}$
    is the identity, so faithfulness gives naturality. With the identity
    counit, the triangles follow from $\overline{P}([r])=1$ and from
    $r=1$ on concept contexts.
\end{proof}

Write $e_{\mathbb{K}}=(c_{I},d_{I})$ for this idempotent. By
Lemma~\ref{characterizations:lem:f-g-closure-closure}, we have
$e_{\mathbb{L}}a e_{\mathbb{K}}=(c_{J}f,d_{I}g)$ for $a=(f,g)$.
Thus each quotient class has a unique representative fixed by these
idempotents on both sides.

One can also identify $\mathbf{LTInfoCon}$ with the category of complete
lattices and maps preserving arbitrary joins, up to equivalence. Indeed,
in a concept context $G_{I}$ identifies the attribute lattice with the
dual of the object lattice. Under this identification the incidence law
for $(f,g)$ is the adjunction $f\dashv G_{I}gF_{J}$. Thus the object map
determines the attribute map uniquely, and every join-preserving object
map gives such a pair via its right adjoint by
\eqref{characterizations:eq:residual-adjunction}. Every complete lattice $L$
occurs in this way in the order context $(L,L^{\mathrm{op}},\le)$.

%% file: sections/closure-system-examples.tex
\section{Completion in closure systems and topology}
\label{characterizations:sec:closure-topology}

Taking the maximal elements of a set can fail to preserve inclusion,
as can exchanging two dense open sets. Both maps can induce the
identity on closed extents. We first consider contexts in which each
column has a unique representing attribute.

\input{sections/parts/closure-systems-pareto-frontiers}

\input{sections/parts/topological-closed-set-contexts}

%% file: sections/parts/closure-systems-pareto-frontiers.tex
\subsection{Closure systems and Pareto frontiers}
\label{characterizations:sec:closure-system-rev-order-target}
\label{characterizations:sec:structural-examples}

Example~\ref{characterizations:ex:independent-completion-conditions}
uses Resende's construction \cite[Example~3.5]{verified:resende}.
For a closure operator $c_{I}$ on a complete lattice $\X$, put
$\Theta(\X,c_{I})=(\X,\Fix(c_{I})^{\mathrm{op}},\le)$.
Joins of attributes are ambient meets of closed elements.
Since $A\le u$ iff $c_{I}(A)\le u$ for closed
$u$, we have $F_{I}(A)=c_{I}(A)$ and $G_{I}(u)=u$. Thus each column
has a unique representing attribute and the intent closure is the identity.

For maps preserving arbitrary joins, the companion can therefore be
read off from the right adjoint \cite[Example~4.3]{verified:resende}.

\begin{corollary}[Continuity and residual closedness]
    \label{characterizations:cor:closure-system-inverse-image-stability}
    Let $f\colon\X\to\Y$ preserve arbitrary joins. Between
    $\Theta(\X,c_{I})$ and $\Theta(\Y,c_{J})$, the map $f$ admits a
    companion if and only if $fc_{I}\le c_{J}f$. Equivalently,
    $f^{*}(v)$ must be $c_{I}$-closed for every $c_{J}$-closed $v$.
    The unique companion is then $g(v)=f^{*}(v)$.
\end{corollary}
\begin{proof}
    Proposition~\ref{characterizations:prop:join-homomorphism-completion}%
    \textup{(i)} gives the first equivalence. For each $c_{J}$-closed
    $v$, the adjunction $f\dashv f^{*}$ gives
    $f^{-1}[\mathord{\downarrow}v]=\mathord{\downarrow}f^{*}(v)$.
    By Corollary~\ref{characterizations:cor:principal-ideal-completion},
    a companion exists exactly when all these generators are
    $c_{I}$-closed. Since $G_{I}(u)=u$ for each attribute $u$, only
    $f^{*}(v)$ can represent the inverse image at $v$.
\end{proof}

The concepts are the pairs $(u,u)$ with $u$ closed. On closed elements
the adjunction reads $c_{J}f(u)\le v$ iff $u\le f^{*}(v)$.
Identity closures recover $f\dashv g$. If $c_{I}\le c_{J}$ on $\X$,
every $c_{J}$-closed element is $c_{I}$-closed, so the identity on $\X$
induces $u\mapsto c_{J}(u)$ left adjoint to inclusion.

Let $T$ be a linear map between vector spaces over a common field.
Equip their powersets with span closure
\cite{characterizations:birkhoff-1967-lattice-theory}.
Direct image preserves unions and satisfies
$T[\operatorname{span}(A)]=\operatorname{span}(T[A])$. Its companion
on subspaces is $v\mapsto T^{-1}[v]$.

Taking maximal elements after a direct image can destroy monotonicity
under inclusion. In Pareto algebra one asks when dominated configurations
can be discarded before applying an operation
\cite[Section~6.1, Eq.~(1)]{geilen-pareto-2005}. For finite posets the
answer for direct images depends on the monotonicity of the point map.

\begin{example}[Pareto frontiers under a change of poset]
    \label{characterizations:ex:pareto-frontier}
    Let $P,Q$ be finite posets and $t\colon P\to Q$ a function. Equip
    their powersets with the down-set closures $c_{I}$ and $c_{J}$.
    Write $\max_{P}A$ for the set of maximal elements of $A\subseteq P$
    and put $F_{t}(A)=\max_{Q}t[\max_{P}A]$. The following conditions
    are equivalent:
    \begin{enumerate}[label=\textup{(\roman*)},nosep]
        \item $t$ is monotone.
        \item $F_{t}(A)=\max_{Q}t[A]$ for every $A\subseteq P$.
        \item $F_{t}$ admits a companion from
              $\Theta(\mathcal{P}(P),c_{I})$ to $\Theta(\mathcal{P}(Q),c_{J})$.
    \end{enumerate}
    If $t$ is monotone, every $a\in A$ lies below some $m\in\max_{P}A$,
    so $t(a)\le t(m)$. Thus $t[A]$ and $t[\max_{P}A]$ generate the
    same lower set and have the same maximal elements, also for empty $A$.
    Conversely, apply \textup{(ii)} to $A=\{a,b\}$ with $a<b$.
    It gives $\max_{Q}\{t(a),t(b)\}=\{t(b)\}$, hence $t(a)\le t(b)$.

    For a lower set $D\subseteq Q$, the incidence law on singletons
    forces $g(D)=t^{-1}[D]$. These preimages are lower whenever $t$ is
    monotone. Conversely, if they are all lower, take
    $D=\mathord{\downarrow}t(b)$ for $a\le b$ to get $t(a)\le t(b)$.
    Under \textup{(ii)}, $F_{t}(A)\subseteq D$ holds exactly when
    $t[A]\subseteq D$, or equivalently $A\subseteq t^{-1}[D]$.
    This proves \textup{(iii)} and identifies the unique companion.

    For $t=1_{P}$ the resulting endomorphism is $(\max_{P},1)$.
    It induces the identity on lower sets. If $a<b$, enlarging $\{a\}$
    to $\{a,b\}$ replaces the frontier $\{a\}$ by $\{b\}$, so the
    object component need not preserve inclusion.
\end{example}

Here the companion takes inverse images of lower sets. Replacing lower
sets by topologically closed sets leads to the usual continuity test.

%% file: sections/parts/topological-closed-set-contexts.tex
\subsection{Closed sets, bitopological spaces and biframes}
\label{characterizations:sec:closed-sets-inv-order-target}

Equip $\mathcal{P}(M)$ and $\mathcal{P}(N)$ with the topological
closures $c_{I}$ and $c_{J}$ of the spaces $M$ and $N$. For a
point map $h\colon M\to N$, the right adjoint of direct image is inverse
image. By
Corollary~\ref{characterizations:cor:closure-system-inverse-image-stability},
direct image admits a companion precisely when $h^{-1}[D]$ is closed
for every closed $D$, that is, when $h$ is continuous
\cite{characterizations:kuratowski-1922-closure,
    characterizations:engelking-1989-general-topology}.
The induced left adjoint sends a closed $u$ to $c_{J}(h[u])$. For the
identity from a discrete two-point space to the indiscrete space on the
same set, this sends either singleton to the whole space.

Direct and inverse images give a faithful functor
$\Theta\colon\mathbf{Top}\to\mathbf{LTInfo}$, since they respect
composition and identities and $h[\{x\}]$ determines $h(x)$.
For a relation $R\subseteq M\times N$, write $R(x)=\{y\mid(x,y)\in R\}$
and $R[A]=\bigcup_{x\in A}R(x)$. The right adjoint of $A\mapsto R[A]$ sends
$D$ to $g(D)=\{x\mid R(x)\subseteq D\}$, since $R[A]\subseteq D$ iff
$A\subseteq g(D)$. Thus $g$ restricts to a companion on closed sets
exactly when $R$ is lower semicontinuous, meaning that
$\{x\mid R(x)\cap O\ne\varnothing\}=M\setminus g(N\setminus O)$ is
open for every open $O\subseteq N$. This yields a witness to the
failure of fullness of $\Theta$.

\begin{example}[A topological infomorphism without a point map]
    \label{characterizations:ex:topological-infomorphism-not-from-function}
    Give $M=\{m\}$ and $N=\{n_{0},n_{1}\}$ the discrete topology.
    Take $R=M\times N$. The companion sends $N$ to $M$ and every
    proper subset of $N$ to $\varnothing$. Since $R[\{m\}]=N$ has two
    elements, no point map induces this direct image.
\end{example}

When objects are open sets, two distinct closed attributes can have
the same interior and hence the same column. We can still determine
the action on closed extents by Corollary~%
\ref{characterizations:cor:normalized-adjoint-completion}.

\begin{example}[Open and closed sets in a bitopological space]
    \label{characterizations:ex:bitopological-open-closed}
    Let $(X,\tau_{1},\tau_{2})$ be a bitopological space. Take the
    $\tau_{1}$-open sets as objects, ordered by inclusion, and the
    $\tau_{2}$-closed sets as attributes, ordered by reverse inclusion.
    Both lattices are complete. Joins are unions of opens and
    intersections of closed sets, respectively.
    Incidence $U\subseteq C$ gives $F_{I}(U)=\operatorname{cl}_{2}U$ and
    $G_{I}(C)=\operatorname{int}_{1}C$, so
    $c_{I}=\operatorname{int}_{1}\operatorname{cl}_{2}$ on $\tau_{1}$.

    Form the same context on $(Y,\sigma_{1},\sigma_{2})$, with extent
    closure $c_{J}$. A function $f\colon\tau_{1}\to\sigma_{1}$ admits a
    companion exactly when $c_{J}f=Hc_{I}$ for some
    $H\colon\Fix(c_{I})\to\Fix(c_{J})$ preserving arbitrary joins.
    On each $c_{I}$-closed object $U$, this identity forces
    $H(U)=c_{J}(f(U))$, so $H$ is unique even when $f$ is nonmonotone.
    When $X$ and $Y$ are the pairwise Stone spaces of bounded
    distributive lattices $L$ and $M$, respectively, these fixed-point
    lattices are the MacNeille completions of $L$ and $M$
    \cite[Theorem~6.23]{bezhanishvili-et-al-bitopological-duality}.
    For Boolean algebras this recovers the regular open sets of their
    Stone spaces
    \cite[Corollary~6.24]{bezhanishvili-et-al-bitopological-duality}.

    Take $X=Y$ to be Cantor space with its usual topology in both roles.
    Fix $p\in X$ and let $U=X\setminus\{p\}$. Since $p$ is not isolated,
    $U$ is a proper dense open set. Let $f$ interchange $U$ and $X$ and
    fix every other open set. The inclusion $U\subsetneq X$ is reversed.
    Yet the only closed set containing $U$ is $X$, so $U$ and $X$ have
    the same attributes. Thus $(f,\mathrm{id})$ is an infomorphism, and
    $c_{I}f=c_{I}$ gives $H=\mathrm{id}$ on the regular open sets.

    In a bispace the first opens are precisely the second closed sets
    \cite[Definition~4.1]{jibladze-alexandroffness}.
    Between two such spaces both extent closures are identities, so a
    map on first opens admits a companion exactly when it preserves
    arbitrary joins.
\end{example}

Writing a closed attribute as $X\setminus V$ turns incidence into
disjointness of the two opens $U$ and $V$. In a biframe $(L,L_{1},L_{2})$,
where the subframes $L_{1},L_{2}$ generate $L$, put $a\,I\,b$ iff
$a\wedge b=0$ for $a\in L_{1}$ and $b\in L_{2}$. Each fiber is a lower
set closed under arbitrary joins by frame distributivity. The Galois maps
are the biframe pseudocomplements \cite[preprint, Section~2.3]%
{picado-pultr-biframes}. Each selects the largest element of the opposite
component disjoint from its argument. Hence the same factorization
criterion applies to maps between first components with closure $G_{I}F_{I}$.

For a $d$-frame $(L_{+},L_{-};\mathrm{con},\mathrm{tot})$, take
consistency as the incidence between its component frames. Each element
$a$ has a largest consistent element $a^{*}$ in the opposite component
\cite[Definition~3.3.1]{klinke-compactifications}.
Thus $a\mathrel{\mathrm{con}}b$ holds precisely when $b\le a^{*}$,
or equivalently $a\le b^{*}$ \cite[Lemma~2.3.13(5)]{jakl-dframes}. The
rows and columns are principal ideals, and the factorization criterion
above applies with double pseudocomplementation as the extent closure.
In a space, consistency means disjointness and totality means that the
two opens cover the space. The Cantor transposition in
Example~\ref{characterizations:ex:bitopological-open-closed} preserves
consistency with the identity on the second opens. Totality fails
at $(X,\varnothing)$, since $f(X)=X\setminus\{p\}$.

%% file: sections/finite-completion.tex
\section{Finite completion}\label{sec:finite-completion}
\label{sec:discussion}\label{sub:future}

On finite lattices, the closed generators of the inverse images of
target columns give a direct test for completion and determine the
normalized companion.

Let $n=|\X|$, $m=|\V|$, and let $t$ be the number of distinct values
$C=G_{J}(v)$. For each such $C$, start with $D=\bot_{\X}$ and scan the
$n$ source elements. Whenever $f(A)\le C$, replace $D$ by $D\vee A$.
At the end of this pass $D=f^{*}(C)$. Make a second pass and test
\[
    A\le D\quad\Longleftrightarrow\quad f(A)\le C
    \qquad(A\in\X).
\]
Failure at $(C,A)$ rules out $\mathord{\downarrow}D$ as the inverse
image. An empty inverse image fails at $A=\bot_{\X}$. If all tests pass,
check $c_{I}(D)=D$. Either a failed comparison or a nonclosed generator
rules out a companion by
Corollary~\ref{characterizations:cor:principal-ideal-completion}.
Otherwise store $F_{I}(D)$ for this $C$. Once all columns pass, assigning
the stored value at $G_{J}(v)$ to each $v$ returns the normalized companion.

In Example~\ref{characterizations:ex:distinct-companions} the two
columns give $D=1$ and $D=a$, respectively. Both pass, and the stored
attributes $F_{I}(1)=0$ and $F_{I}(a)=1$ recover $1_{\V}$. Testing
the nonclosed element $p$ would incorrectly reject this map.

Suppose that the distinct column generators and their indices for the
$m$ attributes are given, and that $f$, the Galois maps, binary joins in
$\X$, and order comparisons in both object lattices are available by
constant-time table lookup. The two passes then take $O(nt)$ operations,
and writing the companion takes $O(m)$ more. The procedure uses $O(t)$
auxiliary storage beyond the input and output. Constructing the tables
from an incidence presentation is a separate cost.

%% file: sections/conclusion.tex
\section{Conclusion}\label{sec:conclusion}

An arbitrary component admits a companion exactly when the inverse
image of each incidence fiber is a principal ideal with a closed
generator. The generators determine the normalized companion. Its other
representatives are exactly the maps with the same pointwise closure.
On finite posets,
the frontier map need not preserve inclusion. Discarding dominated elements
before taking a direct image preserves every final frontier exactly when
the point map is monotone.

Identifying morphisms with the same closed action gives an adjoint
equivalence with $\mathbf{LTInfoCon}$. Closed representatives realize
biextensional collapse. Before quotienting, distinct columns give a
reflection and distinct rows a coreflection. In the powerset and
topological examples, the image of a singleton can rule out any
realization by a point map.

%% file: sections/ai-assistance.tex
\section*{Statements and Declarations}

\noindent\textbf{Funding.} This research received no funding.

\noindent\textbf{Competing interests.} The author has no financial or
non-financial interests relevant to this work to disclose.

\noindent\textbf{Data availability.} No datasets were generated or
analyzed in this study.

\noindent\textbf{Code availability.} The supplement
\texttt{characterizations-lean.zip} contains the Lean~4 sources, build
instructions, and a guide matching the formal results to the paper.
The Lean sources are available at the GitHub tag
\href{https://github.com/levants/lattice-contexts-lean/tree/characterizations-v1.4/characterizations}%
{\texttt{characterizations-v1.4}}.

\noindent\textbf{AI assistance.} The main completion criteria
(Theorems~\ref{characterizations:thm:infomorphism-characterization}
and~\ref{characterizations:thm:infomorphism-characterization-dual})
and the proof ideas behind them are the author's. The author used OpenAI
Codex to draft and revise the exposition from his manuscript and
arguments, expand and correct proofs, suggest supplementary corollaries,
propositions, examples, and counterexamples, and assist with literature
searches and comparisons. Codex also assisted with LaTeX checks and the
Lean~4 formalization and verification code. The author used Claude and
Gemini to compare proposed examples and related work. The author takes
full responsibility for the mathematical statements, proofs, examples,
and citations in this manuscript.